\documentclass[reqno, 11pt]{amsart}
\usepackage{palatino,euler}
\usepackage[foot]{amsaddr}
\usepackage{amsfonts}
\usepackage{amsthm}
\usepackage[margin=1in]{geometry}
\usepackage{xcolor}
\usepackage[colorlinks,
    linkcolor={red},
    citecolor={blue},
    urlcolor={blue}]{hyperref}

\newtheorem{lemma}{Lemma}[section]
\newtheorem{theorem}[lemma]{Theorem}
\newtheorem{corollary}[lemma]{Corollary}
\newtheorem{proposition}[lemma]{Proposition}

\theoremstyle{definition}
\newtheorem{definition}[lemma]{Definition}
\newtheorem{remark}[lemma]{Remark}

\newtheorem{example}[lemma]{Example}

\usepackage{mathtools,tikz}
\usepackage{graphicx,float}
\usepackage{subcaption}
\usetikzlibrary{arrows,decorations.pathmorphing,backgrounds,calc,math,intersections,angles,patterns}

\def\R{{\mathbb R}}
\def\N{{\mathbb N}}
\def\Z{{\mathbb Z}}
\def\D{{\mathcal D}}
\def\K{{\mathcal K}}

\newcommand{\PPS}{\mathrm{PPS}}
\newcommand{\Latt}{\mathrm{Latt}}
\newcommand{\Isom}{\mathrm{Isom}}

\begin{document}

\title[Coarse geometry of spaces of periodic point sets...]{Coarse geometry of spaces of periodic point sets and lattices with bounded packing and
covering radii}

\author{Michael Bruner}
\address{Mathematics Department, University of Montana, USA}
\email{michael1.bruner@umconnect.umt.edu}

\author{Nathan Dutzi}
\address{Mathematics Department, Montana Technological University, USA}
\email{ndutzi@mtech.edu}

\author{Atish Mitra}
\address{Mathematics Department, Montana Technological University, USA}
\email{amitra@mtech.edu}

 \author{\v{Z}iga Virk}
\address{Faculty of Computer and Information Science, University of Ljubljana, Slovenia}
\email{ziga.virk@fri.uni-lj.si}

\begin{abstract} 
The bottleneck and Euclidean bottleneck distances make the family of periodic
point sets of a fixed density $\kappa$ in $\R^d$ into a metric space, and
one may ask how the large-scale geometry of that space relates to Hilbert space.
Garber, Virk, and Zava 
showed that imposing only a lower bound $r$ on
the packing radius, or only an upper bound $R$ on the covering radius, already
obstructs coarse embeddability into any uniformly convex Banach space (including the Hilbert space), and they
asked 
whether embeddability is recovered once both bounds are
imposed at once, i.e.\ for $\PPS^{R}_r(\R^d,\kappa)$. We almost completely resolve the
periodic-point-set part of their question in the negative: given any  $2r<\kappa^{-1}<2R$, even with $\kappa$
fixed, packing radius bounded below by $r$, and covering radius bounded above by
$R \sqrt{d}$, the space $\PPS^{R\sqrt{d}}_r(\R^d,\kappa^d)$ does not coarsely
embed into any uniformly convex Banach space (including the Hilbert space) in any of the mentioned two metrics.
We also prove that the space of orthogonal lattices of density $\kappa>0$ in $\R^d$ is a quasi-ultrametric space, hence has asymptotic dimension zero and coarsely embeds into Hilbert space in either of the two metrics mentioned above.
We mention how our main result poses an obstruction to the controlled vectorization of structures in crystallography.
\end{abstract}



\maketitle

\section{Introduction}
A recurring strategy in geometry is to study a family of objects through the
metric space it forms, and to measure how faithfully that space can be placed
inside a well-understood target such as Hilbert space. For lattices and periodic
point sets in $\R^d$ - the standard discrete models of crystalline
structure - a natural metric is the \emph{Euclidean bottleneck distance}
$d_{EB}$, which records the optimal matching between two configurations,
minimized over isometries of $\R^d$. Because Lipschitz embeddings are too
rigid to exist in many cases of interest, the relevant notion is the
\emph{coarse embedding}, the same large-scale notion that appears in the Novikov
conjecture and, more recently, in the embedding of persistence diagrams and
other data-analytic objects into Hilbert space~\cite{Mitra2021, Mitra2024corr, Mitra2024}.

The metric geometry of these spaces was studied systematically by Garber, Virk,
and Zava~\cite{Garber2023-yv}. Among their results is a sharp dichotomy for coarse
embeddability into uniformly convex Banach spaces: when the density is fixed and
one constrains the packing radius from below ($\PPS_r$) \emph{or} the
covering radius from above ($\PPS^R$), no coarse embedding exists,
whereas suitable two-sided control (e.g.\ bounded motif cardinality or bounded
unit cell) forces boundedness and hence trivial embeddability. The
doubly-restricted space $\PPS^R_r(\R^d,\kappa)$, in which the
packing radius is bounded below by $r$, the covering radius bounded above by $R$, and the
density fixed at $\kappa$, sits exactly on the boundary between these regimes, and its coarse
embeddability was left open (\cite{Garber2023-yv}, Question~2.16).

We resolve the above-mentioned open question in the negative for all $(r, R, \kappa)$ that are sufficiently separated (see the theorem below for the exact details on the separation):

\begin{theorem}[Theorem \ref{thm:main2}]
\label{ThmMain1}
    For $2r<\kappa^{-1}<2R$, $\left(\PPS_r^{R\sqrt d}(\R^d,\kappa^d),d_{B}\right)$ and $\left(\PPS_r^{R\sqrt d}(\R^d,\kappa^d),d_{EB}\right)$ do not coarsely embed in a Hilbert space.
\end{theorem}

The strategy of the proof is as follows.  
We introduce a one-parameter family of configurations, called \emph{dials},
through which every finite rational metric space embeds isometrically into
$\PPS^R_r(\R,\kappa)$ whenever $\frac{1}{2R} < \kappa < \frac{1}{2r}$
(Theorem \ref{Theorem:DialsEB}). Combining the dial construction with the obstruction of
Dranishnikov--Gong--Lafforgue--Yu~\cite{Dranishnikov2002-cr} and Lafforgue \cite{Lafforgue2008} yields the non-embedding result
(Theorem \ref{thm:main}). These techniques are extended into higher dimensions in a conceptually natural but technically involved way.

A practical repercussion of Theorem \ref{ThmMain1} is that any vectorization of the mentioned spaces of periodic point sets, either in a Euclidean or into the Hilbert space, will lose information uncontrollably. 
We also completely resolve the same question for the subspace of orthogonal lattices in $\PPS(\R^d,\kappa)$:

\begin{proposition}
[Proposition \ref{PropOrthLatt}]
    For any fixed density and dimension, the set of orthogonal lattices under either $d_B$ or $d_{EB}$ is quasi-ultra-metric and thus has asymptotic dimension 0 and embeds into Hilbert space.
\end{proposition}

\textbf{Related work and motivation.} The geometry of periodic point sets (PPS) and lattices is an active topic of research. These objects are used in crystallography to model specific materials. The non-uniqueness of presentations reflects the complicated structure of the spaces of PPS and lattices, and has direct repercussions for the corresponding material analysis. In \cite{Edelsbrunner2021} the authors introduced the density fingerprint as a convenient representation of PPS.  On the one hand, this motivated further analytical descriptions of PPS and lattices in terms of Pointwise Distance Distributions \cite{Widdowson2022}, more specific invariants for $2$-dimensional lattices \cite{Kurlin2024lattices}, and their applications in crystal analysis \cite{WiddowsonKurlinSIAP}.
On the other hand, it motivated the questions of mapping certain spaces of PPS and lattices into the Hilbert space with the least amount of distortion to the metric (either bi-Lipschitzly or by a coarse embedding). This is the basic premise of \cite{Garber2023-yv}, which uses coarse geometry tools \cite{Zava2025} to detect obstructions to such maps and embeddings. Similar tools were used in \cite{Mitra2021, Mitra2024corr, Mitra2024} to vectorize persistent homology outputs. On a similar note, \cite{OnusRobins2022, OnusSkraba2023, OnusSkraba2025} explain how to extract homology and persistent homology of a PPS as an alternative descriptor. The extended historical context of PPS and lattices in discrete geometry is nicely summarized in \cite{Garber2023-yv}.

\textbf{Structure of the paper}
\begin{description}
    \item[Section 2] Preliminaries and definitions.
    \item [Section 3] We prove the unboundedness of $\PPS_r^R(\R^d, \kappa)$ and lay out some of the geometric intuition.
    \item [Section 4] We study the  metrically optimal bijections between discrete subsets of $\R$.
    \item [Section 5] We present our basic construction elements called \emph{dials}, combined them into larger motifs, and use them to embed finite rational metric spaces into $(\PPS_r^{R}(\R,\kappa),d_{EB})$ and $(\PPS_r^{R}(\R,\kappa),d_{B})$.
    \item [Section 6] We extend the results of Section 5 to $\R^d$.
    \item [Section 7] Here we complete the non-embeddability results in the context of coarse geometry. 
    \item [Section 8] We prove that the orthogonal lattices within $\PPS(\R^2,\kappa)$ form an quasi-ultra-metric space.
\end{description}

\section{Preliminaries \& Definitions}
In this section, we establish the standard terminology and tools that are used in our exploration of Periodic Point Sets. As this work is motivated in part by the questions posed in our primary source \cite{Garber2023-yv}, we use almost identical definitions and notations and refer the reader to that work for more detail. 

\begin{definition}[Lattices, Lattice Vectors, Unit Cell, Motifs, Periodic Point Sets]
~\\

A \textbf{lattice} in $\R^d$, usually denoted $\Lambda\subset \R^d$, is an additive subgroup of $\R^d$ that is generated by $d$ linearly independent vectors. These vectors $\lambda_1,\dots,\lambda_d$ are called the \textbf{lattice vectors}. The \textbf{Unit Cell} of a lattice is the convex hull of the $2^d$ images of $\mathcal O$ (the origin) under translation by any combination of at most one of each lattice vector. Note that, the orbit of the unit cell forms a tiling of $\R^d$.

A \textbf{motif} in $\R^d$ is a countable (usually finite) set of points in $\R^d$.

Define a \textbf{periodic point set} as $X=\Lambda+P=\{\lambda+x\mid x\in P,\lambda\in\Lambda\}$, where $\Lambda$ is a lattice and P is a motif. Note that in this usage ``+'' is denoting the Minkowski sum.
\end{definition}

\begin{definition}[Covering Radius $R$, Packing Radius $r$, Density $\kappa$]

For a countable set of points $X=x_1,x_2,\dots$ in $\R^d$ one can define:

The \textbf{covering radius} $c(X)$ usually denoted by $R$ as the minimum radius $R$ such that the $R$ balls around $X$ cover $\R^d$, that is:

$$c(X)=\sup_{y\in\R^d}\inf_{x\in X}\|x-y\|.$$

The \textbf{packing radius} $p(X)$, usually denoted by $r$ as the maximum radius $r$ such that no two $r$ balls around distinct elements of $X$ intersect, that is:

$$p(X)=\inf_{i\neq j\in\N}\frac{\|x_i-x_j\|}{2}.$$

The \textbf{density} $\mathrm{den}(X)$, usually denoted by $\kappa$ as the limit of the number of points per unit volume in a ball about the origin ($\mathcal O$) whose radius tends to infinity, that is:

$$\mathrm{den}(X)=\lim_{D\to\infty}\left(\frac{|X\cap B_D(\mathcal O)|}{\mathrm{Vol}(B_D(\mathcal O))}\right).$$

We note that these definitions are not strictly identical to the ones used in \cite{Garber2023-yv}. We have forgone concerns about the differences between open and closed balls and the strictness of inequalities; these minor differences are of no consequence in this work.
\end{definition}

\begin{definition}[Bottleneck Distance $d_B$, Euclidean bottleneck Distance $d_{EB}$, Bottleneck Cost, $\PPS^R_r(\R^d,\kappa)$, Metric Space of Periodic Point Sets.]

Between finite $X,Y\subset\R^d$ with $|X|=|Y|=n$ one can define the \textbf{Bottleneck Distance} denoted by $d_B$ as follows (where $Bij(X,Y)$ is the family of all bijections between $X$ and $Y$ and $\|\cdot\|_2$ is the usual metric on $\R^d$):
$$d_B(X,Y)=\min_{f\in Bij(X,Y)}\max_{i\in[n]}\|x_i-f(x_i)\|_2.$$

The \textbf{Euclidean Bottleneck Distance} $d_{EB}$ is defined between finite subsets in a similar spirit, but with an additional minimum taken over $\Isom(\R^d)$, the family of isometries of $\R^d$:

$$d_{EB}(X,Y)=
\min_{\phi\in \Isom(\R^d)}d_B(\phi(X),Y)=
\min_{\phi\in \Isom(\R^d)}\min_{f\in Bij(X,Y)}\max_{i\in[n]}\|x_i-f(x_i)\|_2.$$ 

Any isometry $\phi\in\Isom(\R^d)$ and bijection $f\in Bij(X_1,X_2)$ establish a bound on the (euclidean) bottleneck distance:
$$d_{B}(X,Y)\leq\max_{i\in[n]}\|x_i-f(x_i)\|_2,~ d_{EB}(X,Y)\leq\max_{i\in[n]}\|\phi(x_i)-f(x_i)\|_2$$ we call this the \textbf{bottleneck cost} of $\phi$ and $f$ and note that taking $\phi$ to be the identity map gives that $d_{EB}(X_1,X_2)\leq d_{B}(X_1,X_2)$.

    In \cite{Garber2023-yv} it is shown that the notions of bottleneck distance and Euclidean bottleneck distance can be extended from finite equicardinal sets to lattices or periodic point sets sets with the same density. This is done in the expected manner, generally replacing the min/max relations with sup/inf relations.

Consequently, the family of periodic point sets with a fixed density $\kappa$, covering radius at most $R$ and packing radius at least $r$ can be equipped with either of these to form a metric space $\PPS^R_r(\R^d,\kappa)$, or $\Latt(\R^d,\kappa)$. For example in the particular case, $R=r$ the space  $\PPS^r_{r}(\R, 1/r)$ is a singleton in $d_{EB}$ and a circle in $d_B$.

In \cite{Garber2023-yv} it is further shown that, the use of infimum is unnecessary as in the case of periodic point sets there is always an isometry/bijection combination that achieves the minimum.

At times it has proven useful to have an equivalent definition for the (Euclidean) bottlenecking distance at hand. This is a consequence of the infinite extension of Hall's Theorem \cite{Hall1948, Hall1986}.

A short observational period leads to the following translation of Hall's Theorem.

\begin{lemma}[Infinite Hall's Theorem]
A locally finite balanced bipartite graph on a countable vertex set $G=(V,E)$ admits a perfect matching iff any finite subset of either partition class has at least as many neighbors as members.
\end{lemma}

This version of Hall's condition gives an equivalent definition for bottleneck distance as (where $B_D(S)=\bigcup_{s\in S}B_D(s)$):
\begin{corollary}
\label{Corollary:Halls}
    Between periodic point sets $X,Y\subset\R^d$ with the same density
    
    $$
      d_B(X,Y)=\inf\{\,D>0\mid \forall\,S\ \text{finite},\
      \begin{cases}
        |S\cap X|\leq|Y\cap B_D(S)| \\
        |S\cap Y|\leq|X\cap B_D(S)|
      \end{cases}.\hspace{-0.1in}
    $$
\end{corollary}

A consequence of this Hall's Condition viewpoint is that the two infimum, one over all isometries and one over all bijections, become discrete problems, i.e. there is always an isometry/bijection combination that achieves the minimum. The fact that these infimum may be replaced with minimums was observed in \cite{Garber2023-yv}, using a different argument.
\end{definition}

Upper bounds on bottlenecking distance can be set by finding a bijection or leveraging the hall condition. Lower bounds will usually be established using the following lemma, or a closely related technique.

\begin{lemma} [Ball Distance Lemma] 

\label{Lemma:MepBalls}

    Suppose $X$ and $Y$ are subsets of $\R^d$. If in $X$ there exists a ball of radius $\epsilon$, $B_\epsilon$, which contains $n$ points, and if there is no ball of radius $M$ in $Y$ with $n$ points, then $d_{EB}(X,Y)>M-\epsilon$.
\begin{proof}
        For the sake of contradiction, assume that if in $X$ there exists some $B_\epsilon$ which contains $n$ points, there is no ball in $Y$ of radius $M$ that contains $n$ points, and that $d_{EB}(X,Y)\leq M-\epsilon$. As $B_M$ contains at most $n-1$ points by assumption, at least one point in the $B_\epsilon$ must match to a point lying outside of $B_M$, and this gives a pair with distance greater than $M-\epsilon$; we have a contradiction.
\end{proof}
\end{lemma}

\section{Unboundedness of $\PPS^R_r(\R^d,\kappa)$}
The results in this section are a special case of some of the results in \cite{Garber2023-yv} and follow directly from results in later sections of this work. The main goal of this section is to motivate our techniques and demonstrate how they work with a few examples.

For each subsection here, we aim to construct a sequence of motifs $P_n$ and lattices $\Lambda_n$ such that $X_n=P_n+\Lambda_n$ is in the selected PPS space and $d_{EB}(X_1,X_n)$ tends to infinity. As the generalizations are apparent, we will give most of our constructions only for the case $d=1=\kappa$. A $d$-fold Cartesian product can correct for any choice of $d\neq 1$. A scaling can correct for any choice of $\kappa\neq1$. 

~\\

\begin{example}[$(\PPS(\R^d, \kappa),d_{EB})$ is unbounded]

Let $\Lambda_n$ be the ``scaled integer lattice'' $n\Z$ and $P_n=\bigcup_{i=1}^n\{i\frac{\epsilon}{n}\}$ for some small $\epsilon>0$.

\begin{tikzpicture}[x=0.9cm,y=1.8cm]

\def\xmin{1}
\def\xmax{12}

\newcommand{\drawPattern}[2]{ 
\begin{scope}[yshift=#2 cm]

    \def\n{#1}

    \node[left] at (0,0) {$X_\n$};
    \draw[->] (0,0) -- (\xmax+1,0);

    \foreach \x in {\xmin,...,\xmax} {

        \pgfmathtruncatemacro{\isMult}{mod(\x-1,\n)==0}

        \ifnum\isMult=1

            \foreach \i in {1,...,\n} {
                \fill[red] (\x + 0.08*\i,0) circle (2.5pt);
            }

        \fi

    }

\end{scope}
}

\drawPattern{1}{4}
\drawPattern{3}{2}
\drawPattern{7}{0}

\end{tikzpicture}

Since each PPS generated here has $n$ points in the motif and a lattice vector of length $n$, the density is fixed at 1. A quick application of Lemma \ref{Lemma:MepBalls} gives that $d_{EB}(X_1,X_n)$ tends to infinity. This example works because we are able to fix the density by creating small, very dense areas that have to spread far apart to map bijectively onto $X_1$.
\end{example}

The first construction uses both very dense areas, that allow no lower bound on the packing radius and very large gaps, that allow no upper bound on the covering radius. So naturally one might hope that enforcing such bounds may lead to more interesting examples. 

\begin{example}[$(\PPS^R(\R^d, \kappa),d_{EB})$ is unbounded]

To achieve a bound on the covering radius, we will modify the first example by adding a copy of the mod $n$ integer lattice to ensure that there are no large voids between points.

That is, the lattice vectors will remain unchanged, but to the motif $P_n$ we add a second point at every integer. Once again, Lemma \ref{Lemma:MepBalls} quickly gives that the sequence is unbounded.

\begin{tikzpicture}[x=0.9cm,y=1.8cm]

\def\xmin{1}
\def\xmax{12}

\newcommand{\drawPattern}[2]{ 
\begin{scope}[yshift=#2 cm]

    \def\n{#1}

    \node[right] at (-2.5,0) {$X_\n$};
    \draw[->] (-1,0) -- (\xmax+1,0);

    \foreach \x in {\xmin,...,\xmax} {
        \fill[black] (\x,0) circle (2pt);
    }

    \foreach \x in {\xmin,...,\xmax} {

        \pgfmathtruncatemacro{\isMult}{mod(\x-1,\n)==0}

        \ifnum\isMult=1

            \foreach \i in {1,...,\n} {
                \fill[red] (\x + 0.08*\i,0) circle (2.5pt);
            }

        \fi

    }

\end{scope}
}

\drawPattern{1}{4}
\drawPattern{3}{2}
\drawPattern{7}{0}

\end{tikzpicture}

\end{example}

\begin{example}[$(\PPS_r(\R^d, \kappa),d_{EB})$ is unbounded]

To achieve a bound on the packing radius $r$, we may modify the first example by spacing out the points. Instead of packing the motif $P_n$ into a unit interval, we will introduce a small but fixed spacing between points. This causes the clusters to grow in size, but once again Lemma \ref{Lemma:MepBalls} will show that the sequence is unbounded.

\begin{tikzpicture}

\def\D{1.5}      
\def\eps{0.3}   

\tikzset{
  mydot/.style={circle,fill=red,inner sep=1.8pt}
}

\draw[->] (-0.8,0) -- (13.2,0);
\node[right] at (-1.8,0) {$X_1$};

\foreach \i in {0,...,9}
{
  \node[mydot] at (\i*\D-0.6,0) {};
}

\draw[->] (-0.8,-2) -- (13.2,-2);
\node[right] at (-1.8,-2) {$X_2$};

\foreach \k in {0,...,4}
{
  \node[mydot] at (-0.5 + 2*\k*\D - \eps/2,-2) {};
  \node[mydot] at (-0.5 + 2*\k*\D + \eps/2,-2) {};
}

\draw[->] (-0.8,-4) -- (13.2,-4);
\node[right] at (-1.8,-4) {$X_5$};

\foreach \x in {-0.6,-0.3,0.0,0.3,0.6,
                7.9,8.2,8.5,8.8,9.1}
{
  \node[mydot] at (\x,-4) {};

}

\end{tikzpicture}

\end{example}

As these examples have shown, a lower bound on the packing radius, or an upper bound on the covering radius alone does not pose a significant obstruction, we can make use of areas of very high (or low, respectively) density to create structure while still bounding the covering (or packing) radius. Note that we are using the lack of a bound on one (packing/covering) radius to create structure despite imposing a bound on the other radius. This motivates the notion that imposing both restrictions together might be significantly stronger, and create a real structural barrier.

\begin{example}[$(\PPS^{R}_r(\R, \kappa),d_{EB})$ is unbounded]
\label{Example:RrUnbound}
To ensure both a lower bound on the packing radius, and an upper bound on the covering radius we first fix a small constant $r'<1$ and a large constant $R'>1$ such that $r'+R'=2$. Ensuring that we never place two points within the same $r'$ interval, and always place at least one point in each $R'$ interval will give bounded packing and covering radius. Taking $P_n=\bigcup_{i=1}^n \{ir',nr'+iR'\}$, that is $n$ points at spacing $r'$ and $n$ points at spacing $R'$ over an interval of length $n(r'+R')=2n$. We can then take $\Lambda_n=2n$ ensuring the density is $1$ as required. Now we define our periodic point sets $X_n=P_n+\Lambda_n$.

\begin{tikzpicture}[x=0.8cm,y=1.4cm]

\def\rs{0.25}   
\def\Rs{1}   
\def\xleft{-0.6}
\def\xright{13.2}

\tikzset{mydot/.style={circle,fill=red,inner sep=1.8pt}}

\newcommand{\drawRow}[2]{
  \begin{scope}[yshift=#2 cm]
    \node[right] at (-1.8,0) {$X_{#1}$};
    \draw[->] (-0.8,0) -- (\xright,0);

    \pgfmathsetmacro{\blocklen}{#1*(\rs+\Rs)}
    \pgfmathtruncatemacro{\numblocks}{max(1,floor((\xright-\xleft)/\blocklen))}

    \foreach \b in {0,...,\numexpr\numblocks-1\relax} {
      \pgfmathsetmacro{\xstart}{\xleft + \b*\blocklen}

      \foreach \i in {0,...,\numexpr#1-1\relax} {
        \node[mydot] at (\xstart + \i*\rs,0) {};
      }

      \pgfmathsetmacro{\xmid}{\xstart + #1*\rs}
      \foreach \i in {0,...,\numexpr#1-1\relax} {
        \node[mydot] at (\xmid + \i*\Rs,0) {};
      }
    }
  \end{scope}
}

\drawRow{1}{2}
\drawRow{2}{0}
\drawRow{5}{-2}

\end{tikzpicture}

Again, Lemma $\ref{Lemma:MepBalls}$ shows that $d_{EB}(X_1,X_n)$ tends to infinity.
\end{example}

Our final example deals with this case vs in full generality.

\begin{theorem}[$(\PPS^{R}_r(\R^d, \kappa),d_{EB})$ is unbounded]
\label{Theorem:Unbounded}
    For any choice of $d$ and $\kappa$ there exists a sequence of Periodic Point Sets with density, $\kappa$, dimension, $d$, and uniformly bounded packing and covering radii, that is unbounded under the Euclidean Bottleneck metric.
\end{theorem}
\begin{proof}
    We rely on the construction from the previous example. For each $n$, we define $P_n=\bigcup_{i=1}^n \{ir',nr'+iR'\}$ and the lattice $\Lambda^d_n$ as the standard basis of $\R^d$ scaled by the magnitude of $\Lambda_n$ from Example \ref{Example:RrUnbound} picking the constants $r'<R'$ such that the final density is $\kappa$.

We now seek to use Lemma \ref{Lemma:MepBalls} to show that $d_{EB}(X_1,X_n)$ tends to infinity. Towards this end we observe that since the space $X_1$ is completely uniform the local density of any large ball is very close to $\kappa$. On the other hand, in $X_n$, there exist balls of radius $\frac{nr'}{2}$ with local density higher than $\kappa$. So, for any $M$, there exists an $n$ such that there is a ball of some radius $\frac{nr'}{2}$ in $X_n$ containing $m$ points where $m$ is such that, no ball of radius less than $nr'-M$ in $X_1$ contains $m$ points.

So by Lemma \ref{Lemma:MepBalls}, $d_{EB}(X_1, X_n)$ tends to infinity showing that even under the restrictions of constant PPS density and bounded packing and covering radii, $(\PPS^{R}_r(\R^d,\kappa), d_{EB})$ is an unbounded metric space.
    
    \end{proof}

\section{Do Not Cross The Wires!}

We now seek to understand the optimal bijections between one dimensional periodic point sets. We will later rely on arguments that require these sets to be the projection of higher dimensional spaces and so will extend this work into the context of multisets.

Let $X,Y\subset\R$ be sets and let $f: X\to Y$ be a bijection. We say that $f$ is \textbf{order preserving} if for all $x_i,x_j\in X$ with $x_i<x_j$ we have that $f(x_i)<f(x_j)$. We define a similar notion for multisets. Let $X,Y\subset\R$ be multisets and let $f: X\to Y$ be a bijection. We say that $f$ is \textbf{weakly order preserving} if for all $x_i,x_j\in X$ with $x_i< x_j$ we have that $f(x_i)\leq f(x_j)$. 

\begin{lemma}\label{Lemma:WireCross1d}
    For two subsets  $X, Y \subset \R$ of the same finite size $n$, there is an order preserving bijection that realizes the bottleneck distance.
\end{lemma}
        
    \begin{proof}
        Consider any bijection $f:X\to Y$ that achieves the bottleneck distance. If $f$ is order preserving then the proof is complete. If $f$ does not preserve order then there exist a ``crossing'' $x_i<x_j$ with $f(x_i)>f(x_j)$.

    A crossing implies $\max\{|x_i-f(x_j)|,|x_j-f(x_i)|\}\leq\max\{|x_i-f(x_i)|,|x_j-f(x_j)|\}$, so swapping the images of $x_i$ and $x_j$ gives a new bijection without increasing the bottleneck cost of $f$. Note that a case analysis shows the total number of crossings is reduced by any uncrossing. Consider a crossing between $x_k<x_l$ that exists after an uncrossing between some $x_i<x_j$.
    \begin{itemize}
        \item If $|\{x_i,x_j\}\cap\{x_k,x_l\}|=0$ then the crossing was not created by the uncrossing.
        \item If $|\{x_i,x_j\}\cap\{x_k,x_l\}|=2$ then the crossing was just uncrossed but still exists, a contradiction.
        \item If $|\{x_i,x_j\}\cap\{x_k,x_l\}|=1$ then there are only 3 points and thus the original bijection, when restricted to these three points and their images, is one of 6 distinct orderings. Of these 6, only 3 can possibly have a crossing after an uncrossing, and in any of these three cases the total number of crossings is reduced.
    \end{itemize}

    Thus, in a finite set, this uncrossing process will always reduce the total number of crossings.
    
    Therefore an order-preserving bijection is optimal.
    \end{proof}

This extends to multisets using the same technique as in Lemma \ref{Lemma:WireCross1d}.

\begin{corollary}\label{Corollary:WireCross1dFiniteMultisets}
    For two multisets $X,Y$ of points in $\R$ of the same (finite) cardinality $n$, there is a weakly order preserving bijection that realizes the bottleneck distance.
\end{corollary}

This extends to infinite sets with packing radius $r>0$ via a compactness argument.
\begin{lemma}\label{Lemma:WireCross1dInfiniteSets}
     For two subsets  $X, Y \subset \R$ with packing radius $r>0$ of the same countable cardinality, for any $\varepsilon>0$ there is an order preserving matching that achieves bottleneck cost at most $d_B(X,Y)+\varepsilon$.
\end{lemma}
\begin{proof} 
    Consider such sets $X,Y$ with $d_B(X,Y)$ finite, and fix $\varepsilon>0$. Fix a bijection $f:X\to Y$ with bottleneck cost at most $d_B(X,Y)+\varepsilon$ and define the limit of a sequence of functions found by consistently uncrossing the closest crossing to $0$ as $f_{OP}$. This is a well defined bijection since the packing radius condition ensures that repeated uncrossing continues to move the closest crossing farther from zero, and once a pair is closer to $0$ than the closest crossing it will never be changed, so every point has a finitely determined image. Since uncrossing does not increase the bottleneck cost, $f_{OP}$ is an order preserving bijection with bottleneck cost at most $d_B(X,Y)+\varepsilon$.
\end{proof}

This extends to infinite multisets with finite repetitions. We interpret the packing radius of a multiset to be the packing radius of the underlying set.

\begin{corollary}\label{Corollary:WireCross1dInfiniteMultisetsFiniteMultiplicity}
    For two multisets of points in $\R$ $X,Y$ with packing radius $r>0$ of the same countable cardinality and no points of infinite multiplicity, for any $\varepsilon>0$ there is a weakly order preserving matching that achieves bottleneck cost at most $d_B(X,Y)+\varepsilon$.
\end{corollary}

The extension to infinite multisets with infinite multiplicities is much more involved. This proof is very geometric, so having paper sketch space available to follow it is advised.

\begin{proposition}\label{Proposition:WireCross1dInfiniteMultisets}
    For two multisets $X,Y$ of points in $\R$ with packing radius $r>0$ with $d_B(X,Y)<\infty$ of the same countable cardinality, there is a weakly order preserving matching that achieves bottleneck cost at most $d_B(X,Y)+\varepsilon$ for all $\varepsilon>0$. 
    \begin{proof}

       Consider such sets $X,Y$ with $d_B(X,Y)$ finite, and fix $\varepsilon>0$. Let $f:X\to Y$ be a bijection with bottleneck cost at most $d_B(X,Y)+\varepsilon$. We will now construct a weakly order preserving matching $f_{OP}:X\to Y$ with bottleneck cost no greater than that of $f$.
      
      \begin{enumerate}

          \item First consider the sets $X_\infty$ and $Y_\infty$, the subsets consisting of the points of infinite multiplicity in $X$ and $Y$ respectively. We assume these sets are non-empty, else Corollary \ref{Corollary:WireCross1dInfiniteMultisetsFiniteMultiplicity} would give the result.

          Define $f_\infty:X_\infty\cup Y_\infty\to X_\infty\cup Y_\infty$ as follows. For $x\in X_\infty$, let $f_\infty(x)\in Y_\infty$ be a closest point of $Y_\infty$ to $x$, breaking ties by choosing the smaller point. Note that this closest point distance is at most $d_B(X,Y)$. For $y\in Y_\infty$, let $f_\infty(y)\in X_\infty$ be a closest point of $X_\infty$ to $y$, breaking ties by choosing the smaller point. We say $x\in X_\infty$ and $y\in Y_\infty$ are associated if $f_\infty(x)=y$ or $f_\infty(y)=x$. By always choosing closest points, this association is weakly order preserving (i.e., it introduces no crossings): if $x_1<x_2$ were associated to $y_2<y_1$, then either $y_2$ would be closer to $x_1$ than $y_1$ or $y_1$ would be closer to $x_2$ than $y_2$, contradicting the closest choice.

          \item Now, place the elements of $X_\infty$ on $\R^2$ along the line $y=1$ and the points of $Y_\infty$ along the line $y=0$, and draw the straight line segment between each associated pair. Let $\mathcal{S}$ denote the strip $\R\times[0,1]$ with these segments removed. Each bounded component $S\subset\mathcal{S}$ is a triangle or a quadrilateral, and there are at most two unbounded components. We seek to define the restriction of the bijection $f_{OP}:X\to Y$ to each region constructively. This can be seen as a generalized version of the "uncrossing" process of Lemma \ref{Lemma:WireCross1d}.

          \item (Triangles) Let $S\subset\mathcal{S}$ be a triangular region. Its boundary contains exactly one horizontal edge, lying on either $y=1$ or $y=0$, and the opposite vertex lies on the other line and has infinite multiplicity. Define $f_S$ by pairing each point of $X$ (or $Y$) lying in the interior of that horizontal edge to the opposite infinite-multiplicity vertex in $Y_\infty$ (or $X_\infty$).

          \item (Quadrilaterals) Let $S\subset\mathcal{S}$ be a quadrilateral region with top vertices $x_L<x_R$ in $X_\infty$ and bottom vertices $y_L<y_R$ in $Y_\infty$. Let $X_S\subset X$ (or $Y_S\subset Y$) denote the multiset of points lying in the interior of the top (or bottom) horizontal edge of $S$.

            Consider the restriction of the nearly optimal bijection $f$ to $X_S$. Since the horizontal edge interior is bounded and contains no infinite multiplicity points, it contains only finitely many points of $X$ (counted with multiplicity). Hence only finitely many points of $X_S$ are matched by $f$ to a corner point $y_L,y_R$ or beyond. Set
            
            $$
                a_L:=|\{x\in X_S: f(x)\le y_L\}|,~ a_R:=|\{x\in X_S: f(x)\ge y_R\}|.
            $$
            $$
                b_L:=|\{y\in Y_S: f^{-1}(y)\le x_L\}|,~ b_R:=|\{y\in Y_S: f^{-1}(y)\ge x_R\}|.
            $$

            Form the finite multisets
             $$
                Y':=Y_S\cup\{y_L\text{ repeated }a_L\}\cup\{y_R\text{ repeated }a_R\}.
            $$
            $$
                X':=X_S\cup\{x_L\text{ repeated }b_L\}\cup\{x_R\text{ repeated }b_R\}.
            $$

            Since $f$ is a bijection we have that $|Y_S|=|X_S|-(a_L+a_R)+(b_L+b_R)$ and thus $$|Y'|=|Y_S|+(a_L+a_R)=|X_S|+(b_L+b_R)=|X'|$$

            Thus $|Y'|=|X'|$, and by construction $d_B(X',Y')\leq d_B(X,Y)+\varepsilon$ so Corollary \ref{Corollary:WireCross1dFiniteMultisets} gives a weakly order preserving bijection $f_S:X'\to Y'$ with bottleneck cost at most the bottleneck cost of $f$.

          \item (Unbounded regions) For an unbounded region $S\subset\mathcal{S}$. Define the multisets $X'$ and $Y'$ exactly as in the quadrilateral case, using only the points on the two horizontal edge-interiors of $S$ and adding finitely many copies of the relevant infinite-multiplicity corner points. By Corollary \ref{Corollary:WireCross1dInfiniteMultisetsFiniteMultiplicity} there exists a weakly order preserving bijection $f_S:X'\to Y'$ with bottleneck cost lower than $d_B(X',Y')+\varepsilon$.

          \item We now aim to stitch together the region-wise bijections $f_S$ (agreeing at shared endpoints) to produce a global bijection $f_{OP}:X\to Y$. In the construction of each $f_S$, expressions such as ``$x_L$ repeated $a_L$'' are interpreted as choosing $a_L$ distinct copies of the point $x_L$ from its (countably) infinite multiplicity in $X$ (and similarly for $x_R,y_L,y_R$). Since each region uses only finitely many such copies and there are only countably many regions, we may choose these copies disjointly across all regions, so the region-by-region definitions do not conflict. Finally, each point of $X_\infty\cup Y_\infty$ still has infinitely many unused copies. Every such point is associated to at least one set of countably many points on the other line. For each associated pair $x\in X_\infty$, $y\in Y_\infty$, match the corresponding countable sets of infinitely many unmatched points bijectively. These pairs have length $|x-y|\leq d_B(X,Y)$ by step~(1), and they lie along the segments drawn in step~(2), so they create no crossings. The resulting map $f_{OP}:X\to Y$ is a weakly order preserving bijection whose bottleneck cost is no more than that of $f$.

       \end{enumerate}
    \end{proof}
\end{proposition}

\newpage

\begin{figure}[H]
    \centering
    \captionsetup[subfigure]{labelformat=empty}

    \begin{subfigure}[t]{\textwidth}
        \centering
        \begin{tikzpicture}[x=1.25cm,y=1.00cm, every node/.style={font=\normalsize}]
            \clip (-1.5,-0.4) rectangle (11.7,2.4);
            \draw[thick] (0,2) -- (11,2);
            \draw[thick] (0,0) -- (11,0);
            \node[anchor=east] at (-0.55,2) {$X_\infty$};
            \node[anchor=east] at (-0.55,0) {$Y_\infty$};
            \node[anchor=east] at (-0.15,2) {$\cdots$};
            \node[anchor=east] at (-0.15,0) {$\cdots$};
            \node[anchor=west] at (11.05,2) {$\cdots$};
            \node[anchor=west] at (11.05,0) {$\cdots$};

            \foreach \x in {0.500000,0.718470,1.063997,1.850184,2.418685,3.381497,4.047417,4.694813,5.670875,6.632720,7.429163,7.625962,8.339288,8.690222,9.573166}{\draw[thick] (\x,2) circle (2.2pt);} 
            \foreach \y in {0.500000,1.012768,1.674628,2.012024,2.592776,2.921011,3.444972,4.258951,4.419664,4.572273,4.878438,5.252354,6.012359,6.426999,6.804792,7.487394,7.598621,7.856046,8.133446,8.451342}{\draw[thick] (\y,0) circle (2.2pt);} 

            \begin{scope}[very thick, black!70]
                \draw (0.500000,2) -- (0.500000,0);
                \draw (0.718470,2) -- (0.500000,0);
                \draw (1.063997,2) -- (1.012768,0);
                \draw (1.850184,2) -- (1.674628,0);
                \draw (1.850184,2) -- (2.012024,0);
                \draw (2.418685,2) -- (2.592776,0);
                \draw (3.381497,2) -- (2.921011,0);
                \draw (3.381497,2) -- (3.444972,0);
                \draw (4.047417,2) -- (4.258951,0);
                \draw (4.694813,2) -- (4.419664,0);
                \draw (4.694813,2) -- (4.572273,0);
                \draw (4.694813,2) -- (4.878438,0);
                \draw (5.670875,2) -- (5.252354,0);
                \draw (5.670875,2) -- (6.012359,0);
                \draw (6.632720,2) -- (6.426999,0);
                \draw (6.632720,2) -- (6.804792,0);
                \draw (7.429163,2) -- (7.487394,0);
                \draw (7.625962,2) -- (7.598621,0);
                \draw (7.625962,2) -- (7.856046,0);
                \draw (8.339288,2) -- (8.133446,0);
                \draw (8.339288,2) -- (8.451342,0);
                \draw (8.690222,2) -- (8.451342,0);
                \draw (9.573166,2) -- (8.451342,0);
            \end{scope}
        \end{tikzpicture}
        \caption{(1) Identify $X_\infty$ and $Y_\infty$, define an association by a ``nearest-neighbor'' rule.}
    \end{subfigure}

    \vspace{0.6em}

    \begin{subfigure}[t]{\textwidth}
        \centering
        \begin{tikzpicture}[x=1.25cm,y=1.00cm, every node/.style={font=\normalsize}]
            \clip (-1.5,-0.4) rectangle (11.7,2.4);
            \draw[thick] (0,2) -- (11,2);
            \draw[thick] (0,0) -- (11,0);
            \node[anchor=east] at (-0.55,2) {$X_\infty$};
            \node[anchor=east] at (-0.55,0) {$Y_\infty$};
            \node[anchor=east] at (-0.15,2) {$\cdots$};
            \node[anchor=east] at (-0.15,0) {$\cdots$};
            \node[anchor=west] at (11.05,2) {$\cdots$};
            \node[anchor=west] at (11.05,0) {$\cdots$};

            \foreach \x in {0.500000,0.718470,1.063997,1.850184,2.418685,3.381497,4.047417,4.694813,5.670875,6.632720,7.429163,7.625962,8.339288,8.690222,9.573166}{\draw[thick] (\x,2) circle (2.2pt);} 
            \foreach \y in {0.500000,1.012768,1.674628,2.012024,2.592776,2.921011,3.444972,4.258951,4.419664,4.572273,4.878438,5.252354,6.012359,6.426999,6.804792,7.487394,7.598621,7.856046,8.133446,8.451342}{\draw[thick] (\y,0) circle (2.2pt);} 

            \begin{scope}[very thick, black!70]
                \draw (0.500000,2) -- (0.500000,0);
                \draw (0.718470,2) -- (0.500000,0);
                \draw (1.063997,2) -- (1.012768,0);
                \draw (1.850184,2) -- (1.674628,0);
                \draw (1.850184,2) -- (2.012024,0);
                \draw (2.418685,2) -- (2.592776,0);
                \draw (3.381497,2) -- (2.921011,0);
                \draw (3.381497,2) -- (3.444972,0);
                \draw (4.047417,2) -- (4.258951,0);
                \draw (4.694813,2) -- (4.419664,0);
                \draw (4.694813,2) -- (4.572273,0);
                \draw (4.694813,2) -- (4.878438,0);
                \draw (5.670875,2) -- (5.252354,0);
                \draw (5.670875,2) -- (6.012359,0);
                \draw (6.632720,2) -- (6.426999,0);
                \draw (6.632720,2) -- (6.804792,0);
                \draw (7.429163,2) -- (7.487394,0);
                \draw (7.625962,2) -- (7.598621,0);
                \draw (7.625962,2) -- (7.856046,0);
                \draw (8.339288,2) -- (8.133446,0);
                \draw (8.339288,2) -- (8.451342,0);
                \draw (8.690222,2) -- (8.451342,0);
                \draw (9.573166,2) -- (8.451342,0);
            \end{scope}

            \begin{scope}[on background layer]
                \fill[pattern=dots, pattern color=black!45] (0,0) rectangle (11,2);
                \fill[black!10] (9.573166,2) -- (11,2) -- (11,0) -- (8.451342,0) -- cycle;
                \fill[preaction={fill=white}, pattern=north east lines, pattern color=black!45]
                    (0.500000,0) -- (0.500000,2) -- (0.718470,2) -- cycle;
                \fill[preaction={fill=white}, pattern=north east lines, pattern color=black!45]
                    (1.674628,0) -- (2.012024,0) -- (1.850184,2) -- cycle;
                \fill[preaction={fill=white}, pattern=north east lines, pattern color=black!45]
                    (2.921011,0) -- (3.444972,0) -- (3.381497,2) -- cycle;
                \fill[preaction={fill=white}, pattern=north east lines, pattern color=black!45]
                    (4.419664,0) -- (4.572273,0) -- (4.694813,2) -- cycle;
                \fill[preaction={fill=white}, pattern=north east lines, pattern color=black!45]
                    (4.572273,0) -- (4.878438,0) -- (4.694813,2) -- cycle;
                \fill[preaction={fill=white}, pattern=north east lines, pattern color=black!45]
                    (5.252354,0) -- (6.012359,0) -- (5.670875,2) -- cycle;
                \fill[preaction={fill=white}, pattern=north east lines, pattern color=black!45]
                    (6.426999,0) -- (6.804792,0) -- (6.632720,2) -- cycle;
                \fill[preaction={fill=white}, pattern=north east lines, pattern color=black!45]
                    (7.598621,0) -- (7.856046,0) -- (7.625962,2) -- cycle;
                \fill[preaction={fill=white}, pattern=north east lines, pattern color=black!45]
                    (8.133446,0) -- (8.451342,0) -- (8.339288,2) -- cycle;
                \fill[preaction={fill=white}, pattern=north east lines, pattern color=black!45]
                    (8.451342,0) -- (8.339288,2) -- (8.690222,2) -- cycle;
                \fill[preaction={fill=white}, pattern=north east lines, pattern color=black!45]
                    (8.451342,0) -- (8.690222,2) -- (9.573166,2) -- cycle;
            \end{scope}
        \end{tikzpicture}
        \caption{(2) This decomposes $\R\times[0,1]$ into triangular, quadrilateral, and unbounded regions.}
    \end{subfigure}

    \vspace{1.2em}

    \begin{subfigure}[t]{\textwidth}
        \centering
        \begin{tikzpicture}[x=1.25cm,y=1.00cm, every node/.style={font=\normalsize}]
            \clip (-1.5,-0.4) rectangle (11.7,2.4);
            \draw[thick] (0,2) -- (11,2);
            \draw[thick] (0,0) -- (11,0);
            \node[anchor=east] at (-0.55,2) {$X$};
            \node[anchor=east] at (-0.55,0) {$Y$};
            \node[anchor=east] at (-0.15,2) {$\cdots$};
            \node[anchor=east] at (-0.15,0) {$\cdots$};
            \node[anchor=west] at (11.05,2) {$\cdots$};
            \node[anchor=west] at (11.05,0) {$\cdots$};

            \coordinate (yA) at (2.6,0);
            \coordinate (xA1) at (1.6,2);
            \coordinate (xA2) at (3.2,2);
            \coordinate (xA3) at (4.7,2);

            \coordinate (xB)  at (8.6,2);
            \coordinate (yB1) at (7.4,0);
            \coordinate (yB2) at (8.6,0);
            \coordinate (yB3) at (9.8,0);

            \coordinate (xC1) at (5.3,2);
            \coordinate (xC2) at (6.5,2);
            \coordinate (yC1) at (5.9,0);
            \coordinate (yC2) at (7.1,0);

            \begin{scope}[on background layer]
                \fill[preaction={fill=white}, pattern=north east lines, pattern color=black!45]
                    (xA1) -- (xA2) -- (yA) -- cycle;
                \fill[preaction={fill=white}, pattern=north east lines, pattern color=black!45]
                    (xA2) -- (xA3) -- (yA) -- cycle;

                \fill[preaction={fill=white}, pattern=north east lines, pattern color=black!45]
                    (yB1) -- (yB2) -- (xB) -- cycle;
                \fill[preaction={fill=white}, pattern=north east lines, pattern color=black!45]
                    (yB2) -- (yB3) -- (xB) -- cycle;

                \fill[preaction={fill=white}, pattern=north east lines, pattern color=black!45]
                    (xC1) -- (xC2) -- (yC1) -- cycle;
                \fill[preaction={fill=white}, pattern=north east lines, pattern color=black!45]
                    (xC2) -- (yC1) -- (yC2) -- cycle;
            \end{scope}

            \begin{scope}[very thick, black!70]
                \draw (xA1) -- (yA);
                \draw (xA2) -- (yA);
                \draw (xA3) -- (yA);

                \draw (xB) -- (yB1);
                \draw (xB) -- (yB2);
                \draw (xB) -- (yB3);

                \draw (xC1) -- (yC1);
                \draw (xC2) -- (yC1);
                \draw (xC2) -- (yC2);
            \end{scope}

            \foreach \p in {xA1,xA2,xA3,xC1,xC2}{\draw[thick] (\p) circle (2.2pt);} 
            \foreach \p in {yB1,yB2,yB3,yC1,yC2}{\draw[thick] (\p) circle (2.2pt);} 
            \draw[thick] (yA) circle (2.2pt);
            \draw[thick] (xB) circle (2.2pt);

            \foreach \x in {2.0,2.4,3.8,4.2} {
                \fill (\x,2) circle (1.5pt);
                \draw[thin, gray!70] (\x,2) -- (yA);
            }
            \foreach \y in {7.8,8.1,9.1,9.4} {
                \fill (\y,0) circle (1.5pt);
                \draw[thin, gray!70] (xB) -- (\y,0);
            }

            \foreach \x in {5.45,5.70,6.00,6.25} {
                \fill (\x,2) circle (1.5pt);
                \draw[thin, gray!70] (\x,2) -- (yC1);
            }
            \foreach \y in {6.15,6.45,6.75,6.95} {
                \fill (\y,0) circle (1.5pt);
                \draw[thin, gray!70] (xC2) -- (\y,0);
            }
        \end{tikzpicture}
        \caption{(3) Triangle regions: Match every point on the unique horizontal edge to the opposite vertex in $X_\infty$ or $Y_\infty$.}
    \end{subfigure}

    \vspace{1.2em}

    \begin{subfigure}[t]{\textwidth}
        \centering
        \begin{tikzpicture}[x=1.25cm,y=1.00cm, every node/.style={font=\normalsize}]
            \clip (-1.5,-0.4) rectangle (11.7,2.4);
            \draw[thick] (0,2) -- (11,2);
            \draw[thick] (0,0) -- (11,0);
            \node[anchor=east] at (-0.75,2) {$X$};
            \node[anchor=east] at (-0.75,0) {$Y$};
            \node[anchor=east] at (-0.15,2) {$\cdots$};
            \node[anchor=east] at (-0.15,0) {$\cdots$};
            \node[anchor=west] at (11.05,2) {$\cdots$};
            \node[anchor=west] at (11.05,0) {$\cdots$};

            \coordinate (xL) at (2.4,2);
            \coordinate (xR) at (9.0,2);
            \coordinate (yL) at (3.2,0);
            \coordinate (yR) at (8.2,0);

            \begin{scope}[on background layer]
                \fill[pattern=dots, pattern color=black!40]
                    (xL) -- (xR) -- (yR) -- (yL) -- cycle;
            \end{scope}

            \begin{scope}[very thick, black!70]
                \draw (xL) -- (yL);
                \draw (xR) -- (yR);
            \end{scope}

            \foreach \p in {xL,xR,yL,yR} {\draw[thick] (\p) circle (2.2pt);}

            \foreach \x in {2.6,2.9,3.2,3.5,3.8,4.1,4.4,4.7,5.0,5.3,5.6,5.9,6.2,6.5,6.8,7.1,7.4,7.7,8.0,8.3,8.6} {\fill (\x,2) circle (1.4pt);} 
            \foreach \y in {3.6,4.0,4.4,4.9,5.3,5.8,6.2,6.6,7.0,7.3,7.6,7.9} {\fill (\y,0) circle (1.4pt);} 

            \begin{scope}[densely dashed, black!60, line width=0.9pt]
                \draw (2.6,2) -- (2.9,0); 
                \draw (2.9,2) -- (3.0,0); 
                \draw (3.2,2) -- (3.1,0); 

                \draw (3.5,2) -- (4.4,0);
                \draw (3.8,2) -- (4.0,0); 
                \draw (4.1,2) -- (4.9,0);
                \draw (4.4,2) -- (5.3,0);
                \draw (4.7,2) -- (5.8,0);
                \draw (5.0,2) -- (4.4,0); 
                \draw (5.3,2) -- (6.2,0);
                \draw (5.6,2) -- (6.6,0);
                \draw (5.9,2) -- (6.2,0); 
                \draw (6.2,2) -- (7.0,0);
                \draw (6.5,2) -- (7.3,0);
                \draw (6.8,2) -- (7.6,0);
                \draw (7.1,2) -- (7.3,0); 
                \draw (7.4,2) -- (7.9,0);
                \draw (7.7,2) -- (7.6,0); 

                \draw (8.0,2) -- (8.4,0); 
                \draw (8.3,2) -- (8.7,0); 
                \draw (8.6,2) -- (8.9,0); 

                \draw (3.5,2) -- (3.6,0);
            \end{scope}

            \begin{scope}[black!80, line width=1.0pt]

                \draw (2.6,2) -- (yL);
                \draw (2.9,2) -- (yL);
                \draw (3.2,2) -- (yL);

                \draw (3.5,2) -- (3.6,0);
                \draw (3.8,2) -- (4.0,0);
                \draw (4.1,2) -- (4.4,0);
                \draw (4.4,2) -- (4.9,0);
                \draw (4.7,2) -- (5.3,0);
                \draw (5.0,2) -- (5.8,0);
                \draw (5.3,2) -- (6.2,0);
                \draw (5.6,2) -- (6.6,0);
                \draw (5.9,2) -- (7.0,0);
                \draw (6.2,2) -- (7.3,0);
                \draw (6.5,2) -- (7.6,0);
                \draw (6.8,2) -- (7.9,0);

                \draw (7.1,2) -- (yR);
                \draw (7.4,2) -- (yR);
                \draw (7.7,2) -- (yR);
                \draw (8.0,2) -- (yR);
                \draw (8.3,2) -- (yR);
                \draw (8.6,2) -- (yR);
            \end{scope}
        \end{tikzpicture}
        \caption{(4) Quadrilateral regions: Uncross a near-optimal bijection, using finitely many corner points.}
    \end{subfigure}

    \vspace{1.2em}

    \begin{subfigure}[t]{\textwidth}
        \centering
        \begin{tikzpicture}[x=1.25cm,y=1.00cm, every node/.style={font=\normalsize}]
            \clip (-1.5,-0.4) rectangle (11.7,2.4);

            \draw[thick] (0,2) -- (11,2);
            \draw[thick] (0,0) -- (11,0);
            \node[anchor=east] at (-0.75,2) {$X$};
            \node[anchor=east] at (-0.75,0) {$Y$};
            \node[anchor=east] at (-0.15,2) {$\cdots$};
            \node[anchor=east] at (-0.15,0) {$\cdots$};
            \node[anchor=west] at (11.05,2) {$\cdots$};
            \node[anchor=west] at (11.05,0) {$\cdots$};

            \coordinate (xR5) at (2.0,2);
            \coordinate (yR5) at (2.7,0);

            \begin{scope}[on background layer]
                \fill[black!10] (xR5) -- (11,2) -- (11,0) -- (yR5) -- cycle;
            \end{scope}

            \draw[very thick, black!70] (xR5) -- (yR5);

            \foreach \p in {xR5,yR5}{\draw[thick] (\p) circle (2.2pt);}
            \foreach \x in {2.25,2.55,2.85,3.25,3.70,4.20,4.75,5.30,5.90,6.50,7.10,7.70,8.30,8.90,9.50} {\fill (\x,2) circle (2.1pt);} 
            \foreach \y in {3.05,3.35,3.75,4.15,4.55,4.95,5.35,5.75,6.15,6.55,6.95,7.35,7.75,8.15,8.55,8.95,9.35} {\fill (\y,0) circle (2.1pt);} 

            \begin{scope}[densely dashed, black!55, line width=0.9pt]
                \draw (2.25,2) -- (yR5);

                \draw (2.55,2) -- (2.35,0);
                \draw (2.85,2) -- (2.55,0);
                \draw (4.20,2) -- (2.15,0);

                \draw (2.55,2) -- (3.75,0);
                \draw (2.85,2) -- (3.35,0);
                \draw (3.25,2) -- (3.05,0);
                \draw (3.70,2) -- (4.55,0);
                \draw (4.20,2) -- (4.15,0);
                \draw (4.75,2) -- (4.95,0);
                \draw (5.30,2) -- (5.75,0);
                \draw (5.90,2) -- (5.35,0);
                \draw (6.50,2) -- (6.95,0);
                \draw (7.10,2) -- (6.15,0);
                \draw (7.70,2) -- (7.35,0);
                \draw (8.30,2) -- (8.95,0);
                \draw (8.90,2) -- (8.55,0);
                \draw (9.50,2) -- (9.35,0);

                \draw (9.50,2) -- (7.75,0);
                \draw (9.50,2) -- (8.15,0);
            \end{scope}

            \begin{scope}[black!80, line width=1.0pt]
                \draw (2.25,2) -- (yR5);
                \draw (2.55,2) -- (yR5);
                \draw (2.85,2) -- (yR5);

                \draw (3.25,2) -- (3.05,0);
                \draw (3.70,2) -- (3.35,0);
                \draw (4.20,2) -- (3.75,0);
                \draw (4.75,2) -- (4.15,0);
                \draw (5.30,2) -- (4.55,0);
                \draw (5.90,2) -- (4.95,0);
                \draw (6.50,2) -- (5.35,0);
                \draw (7.10,2) -- (5.75,0);
                \draw (7.70,2) -- (6.15,0);
                \draw (8.30,2) -- (6.55,0);
                \draw (8.90,2) -- (6.95,0);
                \draw (9.50,2) -- (7.35,0);

                \draw (9.50,2) -- (7.75,0);
                \draw (9.50,2) -- (8.15,0);
                \draw (9.50,2) -- (8.55,0);
                \draw (9.50,2) -- (8.95,0);
                \draw (9.50,2) -- (9.35,0);
            \end{scope}
        \end{tikzpicture}
        \caption{(5) Unbounded regions: Take the limit of uncrossing a near-optimal bijection}
    \end{subfigure}

    \vspace{1.2em}

    \begin{subfigure}[t]{\textwidth}
        \centering
        \begin{tikzpicture}[x=1.25cm,y=1.00cm, every node/.style={font=\normalsize}]
            \clip (-1.5,-0.4) rectangle (11.7,2.4);

            \draw[thick] (0,2) -- (11,2);
            \draw[thick] (0,0) -- (11,0);
            \node[anchor=east] at (-0.75,2) {$X$};
            \node[anchor=east] at (-0.75,0) {$Y$};
            \node[anchor=east] at (-0.15,2) {$\cdots$};
            \node[anchor=east] at (-0.15,0) {$\cdots$};
            \node[anchor=west] at (11.05,2) {$\cdots$};
            \node[anchor=west] at (11.05,0) {$\cdots$};

            \coordinate (yR6a) at (5.0, 1.04); 
            \coordinate (yR6b) at (5.0, 0.92);
            \coordinate (yR6c) at (5.0, 0.80);
            \coordinate (yR6d) at (5.0, 0.68);
            \coordinate (yR6e) at (5.0, 0.56);
            \coordinate (yR6f) at (5.0, 0.44);
            \coordinate (yR6g) at (5.0, 0.32);
            \coordinate (yR6h) at (5.0, 0.20);
            \coordinate (yR6i) at (5.0, 0.08);
            \coordinate (yR6j) at (5.0,-0.04);
            \coordinate (yR6k) at (5.0,-0.16);
            \coordinate (yR6l) at (5.0,-0.28);
            \draw[thick] (yR6a) circle (2.2pt);
            \foreach \p in {yR6b,yR6c,yR6d,yR6e,yR6f,yR6g,yR6h,yR6i,yR6j,yR6k,yR6l}{\fill (\p) circle (2.0pt);}

            \coordinate (xR6) at (5.0,2);
            \draw[thick] (xR6) circle (2.2pt);
        
            \draw[very thick, black!85] (xR6) -- (yR6a);

            \foreach \x in {0.9,1.5,2.2,3.0,3.8,4.4,5.6,6.2,7.0,7.8,8.6,9.2} {\fill (\x,2) circle (2.0pt);} 

            \begin{scope}[black!80, line width=1.0pt]
                \draw (0.9,2) -- (yR6l);
                \draw (1.5,2) -- (yR6k);
                \draw (2.2,2) -- (yR6j);
                \draw (3.0,2) -- (yR6i);
                \draw (3.8,2) -- (yR6h);
                \draw (4.4,2) -- (yR6g);

                \draw (5.6,2) -- (yR6b);
                \draw (6.2,2) -- (yR6c);
                \draw (7.0,2) -- (yR6d);
                \draw (7.8,2) -- (yR6e);
                \draw (8.6,2) -- (yR6f);
                \draw (9.2,2) -- (yR6g);
            \end{scope}
        \end{tikzpicture}
        \caption{(6) Stitching: choose disjoint copies of the infinite-multiplicity points to combine the region-wise bijections.}
    \end{subfigure}

\end{figure}

\newpage

\section{Dials}\label{sec:dials}

This section aims to introduce ``Dials'' a family of configurations in $\R$ whose geometry is simple enough to compute bottleneck distances explicitly and still rich enough to encode metric spaces. We begin by defining the dial construction and recording basic properties. Our general aim is to restrict ourselves to a family of constructions with one-parameter (called the setting of the dial) that can be varied over a wide range to produce a linear change in the bottleneck distance between dials. Our ultimate goal is to tile dials with different settings to build a periodic point set that embeds a finite rational metric space embeds isometrically into both $(\PPS^R_r(\R,\kappa),d_B)$ and $(\PPS^R_r(\R,\kappa),d_{EB})$.

\subsection{Dials in $\R$}
Our first goal is to describe the construction of a "dial" and prove a few basic properties. Before the formal definition we first explain the aim of the construction. A dial in $\R$ is intended to be a finite collection of points in $\R$ such that a tiling of dials satisfy the following properties for parameters $r',\kappa',R'$,
with $r'<\frac{1}{\kappa'}<R'$
:
\begin{enumerate}
    \item Packing radius is at least $r'/2$. 
    \item Covering radius is at most $R'/2$.
    \item Density is exactly $\kappa'$.
\end{enumerate}


On the positive scale, the dial is constructed placing:
\begin{description}
    \item[(a)] a chosen quantity $m$ of points at consecutive distance $r'$,
    \item[(b)] then the appropriate quantity $(\lfloor T\rfloor)$ of points at consecutive distance $R'$ to achieve the density just under $\kappa$',
    \item[(c)]  and then, after the gap of 
    \[
    \lceil T\rceil/\kappa' - \Big(mr' +(\lfloor T\rfloor-m) R'\Big)
    \]  proceed by adding points (up to a total quantity $N$) at consecutive distance $1/\kappa'$.
\end{description}  
The gap between the points of \textbf{(b)} and \textbf{(c)} is chosen so that the total density on the interval from $0$ to the last point of \textbf{(c)} is exactly $\kappa'$. Thereafter every gap is $1/\kappa'$ and the density remains unchanged. The formal definition with the interdependent relationships between the parameters is as follows.

\begin{definition}[\textbf{Dials,Dial Motifs, Dial Periodic Point Sets.}]\label{DefDial}

Denote the set of triples $(r',\kappa',R')\in\R^3$ with $0<r'<\frac{1}{\kappa'}<R'$ as $\K$. Fix $K\in\K$ and $N,m\in \N$. Define
$T(K,m)=\dfrac{m\,(R'-r')}{R'-\frac{1}{\kappa'}}$. For $K\in\K$ and $N,m\in\N$ such that $N\geq T(K,m)$ the \textbf{dial} with \textbf{parameters} $K,N$ and \textbf{setting} $m$ denoted as $\D_K^N(m)\subset \R$ is a collection of $2N+1$ points $x_{-N}\dots,x_0\dots,x_N$ where

$$
x_i=\begin{cases}
ir' & \text{if } 0\le |i|<m,\\
mr'+(i-m)R' & \text{if } m\le i\le T(K,m),\\
-mr'+(i+m)R' & \text{if } -T(K,m)\le i\le -m,\\
\frac{i}{\kappa'} & \text{if } T(K,m)<|i|\le N.
\end{cases}
$$

\begin{figure}[h]
\centering
\begin{tikzpicture}[x=0.95cm,y=1cm,baseline,every node/.style={font=\footnotesize}]
  \def\m{4}  
  \def\T{7}  
  \def\N{10} 
  \def\r{0.35}      
  \def\R{1.40}      
  \def\invk{0.8}   
  \def\pad{0.35}

  \pgfmathsetmacro{\xHigh}{(\m-1)*\r}              
  \pgfmathsetmacro{\xLow}{\m*\r + (\T-\m)*\R}   
  \pgfmathsetmacro{\xOut}{\N*\invk}              

  \fill[blue!15] (-\xHigh-\pad,-0.35) rectangle (\xHigh+\pad,0.35);
  \fill[red!20,pattern=north east lines,pattern color=red!55]
    (-\xLow-\pad,-0.35) rectangle (-\xHigh-\pad,0.35);
  \fill[red!20,pattern=north east lines,pattern color=red!55]
    (\xHigh+\pad,-0.35) rectangle (\xLow+\pad,0.35);
  \fill[teal!18,pattern=dots,pattern color=teal!70]
    (-\xOut-\pad,-0.35) rectangle (-\xLow-\pad,0.35);
  \fill[teal!18,pattern=dots,pattern color=teal!70]
    (\xLow+\pad,-0.35) rectangle (\xOut+\pad,0.35);

  \draw[thick] (-\xOut-\pad,0) -- (\xOut+\pad,0);

  \foreach \i in {-\N,...,\N}{
    \pgfmathtruncatemacro{\ai}{abs(\i)}

    \ifnum\ai<\m
      \pgfmathsetmacro{\xx}{\i*\r}
      \fill (\xx,0) circle (1.6pt);
    \else\ifnum\ai=\m
      \ifnum\i<0 \def\sgn{-1}\else \def\sgn{1}\fi
      \pgfmathsetmacro{\xx}{\sgn*(\m*\r)}
      \fill (\xx,0) circle (1.6pt);
    \else\ifnum\ai>\T
      \pgfmathsetmacro{\xx}{\i*\invk}
      \fill (\xx,0) circle (1.6pt);
    \else
      \ifnum\i<0 \def\sgn{-1}\else \def\sgn{1}\fi
      \pgfmathsetmacro{\xx}{\sgn*(\m*\r + (\ai-\m)*\R)}
      \draw[thick] (\xx,0) circle (1.8pt);
    \fi\fi\fi
  }

  \pgfmathsetmacro{\midHigh}{0}
  \pgfmathsetmacro{\midLowR}{(\xHigh+\xLow)/2}
  \pgfmathsetmacro{\midPadR}{(\xLow+\xOut)/2}
  \def\yLab{-0.52}

  \node[below] at (-\midPadR-0.90,\yLab) {density $\kappa'$};
  \node[below] at (-\midLowR,\yLab)      {density $1/R'$};
  \node[below] at (-0.85,\yLab)          {density $1/r'$};

  \draw[<->] (2*\r,\yLab) -- (3*\r,\yLab) node[midway,below] {$r'$};

  \pgfmathtruncatemacro{\iR}{(\m+\T-1)/2}
  \pgfmathsetmacro{\xRi}{\m*\r + (\iR-\m)*\R}
  \pgfmathsetmacro{\xRip}{\xRi + \R}
  \draw[<->] (\xRi,\yLab) -- (\xRip,\yLab) node[midway,below] {$R'$};

  \pgfmathsetmacro{\xKa}{(\T+1)*\invk}
  \pgfmathsetmacro{\xKb}{(\T+2)*\invk}
  \draw[<->] (\xKa,\yLab) -- (\xKb,\yLab) node[midway,below] {$1/\kappa'$};

  \draw[|-|,thick] (-\xOut-\pad,-1.30) -- (\xOut+\pad,-1.30)
    node[midway,below] {overall density $\kappa'$};

    \def\corr{.35}
    \draw[dotted](0,0)--(0,1)node{$0$};
    \draw[dotted](\xHigh+\pad,0)--(\xHigh+\pad,1)node{$m$};
    \draw[dotted](\xLow+\pad,0)--(\xLow+\pad,1)node{$T$};
    \draw[dotted](\xOut+\pad-\corr,0)--(\xOut+\pad-\corr,1)node{$N$};
\end{tikzpicture}
\caption{Schematic of a dial $\D_K^{10}(4)$. Labels $0, m, T, N$ depict the indices of the points, not the distance to $0$. Label $T$ might not be an integer, so it is positioned between the points with the indices $\lfloor T \rfloor $ and $\lceil T \rceil$.}
\label{fig:dial-schematic}
\end{figure}
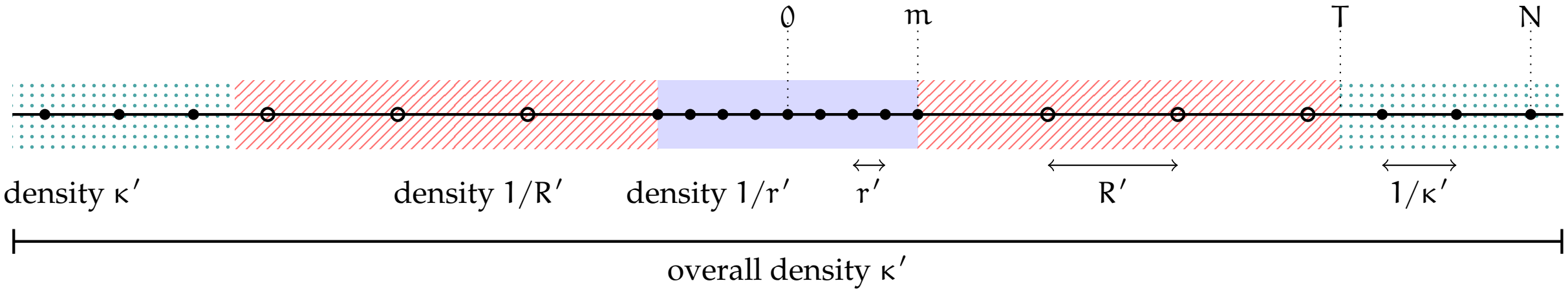

    That is, the dial consists of a high density region around 0 consisting of $2m+1$ points placed  with a spacing of $r'$ between them. Then, to either side of the high density region there is a low density region where points are placed at a spacing of $R'$ until the overall density returns to $\kappa'$. Finally points are padded to either side of the low density region at spacing $\frac{1}{\kappa'}$ until the total number of points is $2N+1$. The requirement that $N\geq T(K,m)$ ensures that there is enough room in a dial for the low density region to be large enough to ensure the overall density of $\kappa'$ can be achieved. We will call a dial that achieves $N\geq T(K,m)$ \textbf{valid}, and a choice with $N< T(K,m)$ invalid. In this work we will ensure all dials are valid.

A dial may be centered at any $a\in\R$, denoted $a+\D_K^N(m)$ and defined by translating by $a$.

A \textbf{dial motif} is a collection of dials with identical parameters $K,N$, but generally different settings whose centers are each offset by $(2N+1)/\kappa'$ from the previous.

We will denote such a motif with settings $(m_1,m_2,\dots,m_n)=\vec m$ by
$$\mathcal M_\K^N(\vec m)$$

A dial motif combined with a lattice vector such that the centers of consecutive dials are always offset by $(2N+1)/\kappa'$ is a \textbf{dial periodic point set} (or a \textbf{dial PPS}). Noting that the lattice vector can be assumed from the size and count of dials in the motif we will denote such a $\PPS$ as a function of its motifs settings:

$$\D\PPS_\K^N(\vec m)$$

The definition of a valid dial will be extended to dial motifs when each of the underlying dials is valid, and to dial periodic point sets when the underlying dial motif is valid.
\end{definition}

\begin{lemma}
\label{Lemma:rRforDialPPS}
    For $K=(r',\kappa',R')\in\K$, a valid dial PPS $\D\PPS_\K^N(m_1,\dots,m_n)$ has density $\kappa'$, covering radius $R'/2$, and packing radius $r'/2$.
    \begin{proof}
        A dial consists of $2N+1$ points spanning a distance of $\frac{2N}{\kappa'}$. The offset of the center of each dial is chosen such that the last point of one dial and the first point of the next are offset by $\frac{1}{\kappa'}$. These two facts imply that the density is $\kappa'$. The points inside a dial have covering radius $R'/2$ and packing radius $r'/2$ as the definition of $x_i$ follows the dial structure \textbf{(a)}-\textbf{(c)} above. 
    \end{proof}
\end{lemma}

         Lemma \ref{Lemma:MepBalls} gives a few quick lower bounds on the bottleneck distance between dial settings. In general we will seek better estimates but, these quick and crude bounds will improve the clarity of our argument when precision is not required.
            \begin{lemma}[Guard Dials] \label{Lemma:Guard}
           The bottleneck distance between valid dials at settings $m$ and $m'>m$ is at least $(m'-m)(\frac{1}{\kappa'}-r')$. 
           \begin{proof}
               In a dial at setting $m'$ there is a ball of radius $m'r'$ that contains $2m'+1$ points. Meanwhile in a dial at setting $m$ the smallest ball containing $2m'+1$ points has radius greater than $mr'+\frac{|m'-m|}{\kappa'}$ so by Lemma \ref{Lemma:MepBalls} the bottleneck distance is at least $mr'+\frac{m'-m}{\kappa'}-m'r'=(m'-m)(\frac{1}{\kappa'}-r')$.
           \end{proof}
       \end{lemma}

In some cases, we will require strong control over the exact bottleneck distance between dials, towards this end we leverage the ``wire crossing'' results of the previous section on the structure of optimal bijections. The goal of the following Lemma is to allow us to fix parameters $K,N$ in advance so that a wide range of bottleneck distances between dials can be achieved, and so that, in this range, the bottleneck distances between dials can be determined by a linear function of the difference in settings.
        
\begin{lemma}[Linear Regime]\label{Lemma:DialLinear}
For any choice of parameters $K\in\K$ and ``maximum difference'' $D\in\N$ there exists a size $N\in\N$ and ``base setting'' $m$ such that:
\begin{itemize}
    \item For all $m_i\in[m,m+D]\subset\N$, $\D_K^N(m_i)$ is valid
    \item For all $m_1,m_2\in[m,m+D]\subset\N$, $d_B(\D_K^N(m_1),\D_K^N(m_2))=|m_1-m_2|(R'-r').$
\end{itemize}
Moreover the chosen $m$ and $N$ may be larger than any arbitrary value.
\end{lemma}

\begin{proof}
Lemma \ref{Lemma:WireCross1d}, gives the structure of a bijection between two dials that achieves the bottleneck distance. Since we know that matching points with the same indices achieves the bottleneck distance, and have an explicit formula for the position of each point, the distance between a point and its image in dials set to $m$ and $m+d$ is can be directly computed as a function of the index, leading to the following equation:
$$
\resizebox{\textwidth}{!}{$
 d_B(\D_K^N(m),\D_K^N(m+d))
 =\max_{i\in[N]}\begin{cases}
      0   &\text{ for } i\leq m\\
      (i-m)(R'-r')   &\text{ for } m\leq i\leq T(K,m)\text{ and } i\leq m+d\\
      (R'-r')d   &\text{ for } m\leq i\leq T(K,m)\text{ and } m+d\leq i\leq T(K,m+d)\\
      i\left(\frac{1}{\kappa'}-r'\right)   &\text{ for } T(K,m)\leq i\leq N\text{ and } i\leq m+d\\
      i\left(\frac{1}{\kappa'}-R'\right)+\left(R'-r'\right)\left(m+d\right)   &\text{ for } T(K,m)\leq i\leq N\text{ and } m+d\leq i\leq T(K,m+d)\\
      0  &\text{ for } T(K,m)\leq i\leq N\text{ and } T(K,m+d)\leq i\leq N\\
\end{cases}.
$}
$$

    This is a piecewise linear function, so the maximum value will be at the left endpoint of the only line with negative slope. This will be the minimum value of $i$ such that
    $$ T(K,m)\leq i\leq N\text{ and }m+d\leq i\leq T(K,m+d).$$
    So the maximum pairwise distance, and thus the bottleneck distance is:
    $$\begin{cases}
        T(K,m)\left(\frac{1}{\kappa'}-R'\right)+\left(R'-r'\right)\left(m+d\right)=d(R'-r') &\text{ if } m+d \leq T(K,m)\\
        (m+d)\left(\frac{1}{\kappa'}-R'\right)+\left(R'-r'\right)\left(m+d\right)=(m+d)\left(\frac{1}{\kappa'}-r'\right) &\text{ if } T(K,m) \leq m+d
    \end{cases}.$$
We make special note that, in the first case, the distance is a constant multiple of $d$. This is the key observation that gives dials enough flexibility to encode metric spaces.

Recall that $T(K,m)=\dfrac{m\,(R'-r')}{R'-\frac{1}{\kappa'}}$ and $r'<\frac{1}{\kappa'}<R'$. This gives that
$\frac{r'-R'}{\frac{1}{\kappa'}-R'}>1,$
so for any fixed $D$ and $K$ we may choose $m$ large enough that
$m+D\leq T(K,m).$ This gives that for all valid settings $m_1,m_2\in[m,m+D]\subset\N$, we have
$d_B(\D_K^N(m_1),\D_K^N(m_2))=|m_1-m_2|(R'-r').$ Finally, by choosing $N> T(K,m+D)$ we can ensure that all settings $m_i\in [m,m+D]\subset\N$ are valid.
\end{proof}

Having a sound grasp on the bottleneck distance between dials makes computing the bottleneck distance between dial PPS a purely mechanical operation.

\begin{corollary}\label{Corollary:DialwiseBottleneck}

    Fix $K\in\K$, $D\in\N$ and $n\in\N$ then take $N,m$ such that Lemma \ref{Lemma:DialLinear} applies. Let $X=\D\PPS_\K^N(\vec x)$ and $Y=\D\PPS_\K^N(\vec y)$ be dial PPS with settings $\vec x,\vec y\in[m,m+D]^n\subset\N^n$.

    Then $$d_B(X,Y)=\max_{i\in [n]} |x_i-y_i|(R'-r')$$

    That is, the bottleneck distance between dial PPS is the bottleneck distance between the dials with same index that have the largest difference in settings. 
\end{corollary}
\begin{proof}
    By Proposition \ref{Proposition:WireCross1dInfiniteMultisets} there is an order preserving bijection that is optimal. Each order preserving bijection is determined by the offset that it has between dial center points. Any offset greater than zero that decreases that distance between a point $p$ and its image, will increase the distance between the point opposite the center of the dial containing $p$ from $p$. Thus the optimal bijection has no shift and matches dials to dials. Since all parameters and settings were chosen to be in the scope of Lemma \ref{Lemma:DialLinear}, the bottleneck distance between dials is a linear function of the difference in their setting, thus the largest bottleneck distance corresponds to the largest difference in setting. Thus $$d_B(X,Y)=\max_{i\in [n]} |x_i-y_i|(R'-r')$$
\end{proof}

Corollary \ref{Corollary:DialwiseBottleneck} is sufficient to prove the non-embedding result for $(\PPS^R_r(\R,\kappa),d_B)$ this is done in Theorem \ref{thm:main}. To achieve the same result for Euclidean bottleneck distance we rely on the following lemma to show that relatively small translations do not reduce the bottleneck distance.

\begin{lemma}[Partial Matching Lemma]\label{Lemma:NoPartMatch}

For fixed $K\in\K$, and $D\in\N$ there exists a size $N$ and base setting $m$ such that for dial PPS $X=\D\PPS_\K^N(\vec x)$ and $Y=\D\PPS_\K^N(\vec y)$ with settings $\vec x,\vec y\in[m,m+D]^n\subset\N^n$.
\begin{itemize}
    \item All dials are valid
    \item All dials are in the linear regime
    \item No translation of magnitude less than $\frac{N}{\kappa'}-r'(m+D)-d_B(X,Y)$ reduces the bottleneck distance between the PPS.
\end{itemize}
\end{lemma}
\begin{proof}

    First, observe that Lemma \ref{Lemma:DialLinear} allows us to ensure the first two points for an arbitrarily large $m$ and $N$. So we may fix $m$ and $N$ vial \ref{Lemma:DialLinear} so that the first two points hold, so that $T(K,m)(\frac{1}{\kappa'}-r') > 2D(R'-r')$ and so that $m(\frac{1}{\kappa'}-r')>D(R'-r')$.

     Consider the pair of dials with the same indices that have the maximum pairwise difference in setting $X_i=\D_K^N(m_1)=\{x_{-N},\dots,x_0,\dots,x_N\}$ and $Y_i=\D_K^N(m_2)=\{y_{-N},\dots,y_0,\dots,y_N\}$. WLOG assume that $m_1>m_2$ and thus all parameters and settings being in the scope of Lemma \ref{Lemma:DialLinear} gives $d_B(X,Y)=d_B(X_i,Y_i)=(R'-r')(m_1-m_2)$.

     Now let $f:\R\to\R$ be a translation of magnitude less than $\frac{N}{\kappa'}-r'(m+D)-d_B(X,Y)\leq \frac{N}{\kappa'}-r'(m+D)-D(R'-r')$ and let $g:f(X)\to Y$ be a bijection that achieves $d_B(f(X),Y)$.

     Denote the  $2m_1+1$ dense points at the center of $X_i$ as the set $X_i^{r'}$ and note that by choice of the maximum translation length we have $g(X_i^{r'})\subset Y_i$ since if any $x\in X_i^{r'}$ has image $g(x)=y\not\in Y_i$. We can compute 
     $$d_{B}(f(X),Y)\geq|f(x)-g(x)|> \frac{N}{\kappa'}-r'(m+D)-(\frac{N}{\kappa'}-r'(m+D)-d_B(X_i,Y_i))=d_B(X_i,Y_i).$$
     Showing that $f$ did not reduce the bottleneck distance.

     We therefore assume that $2m_1+1$ dense points of $X_i^{r'}$ map into $Y_i$. Denote the distinct density regions of $Y_i$ as $Y_i^{R'},Y_i^{\kappa'},Y_i^{r'}$ for the respective density and consider 3 cases.
     \begin{itemize}
         \item Case 1: If $g(f(X_i^{r'}))\cap Y_i^{\kappa'}=\emptyset$ observe that minimum radius of an interval containing $2m_1+1$ points of $Y_i$ that does not intersect $Y_i^{\kappa'}$ is at least $m_2r'+(m_1-m_2)R'$. Since $g$ achieves a bottleneck cost of $d_B{(f(X),Y)}$, and $d_B\geq d_{EB}$ invoking Lemma \ref{Lemma:MepBalls} yields      
        $$d_B(f(X),Y)\geq d_{EB}(f(X_i^{r'}),g'(X_i^{r'}))\geq m_2r'+(m_1-m_2)R'-m_1r'=(m_1-m_2)(R'-r')=d_B(X,Y).$$
        
         \item Case 2: If $g(f(X_i^{r'}))\cap Y_i^{\kappa'}\neq\emptyset$ and $T(K,m_2)<2m_1+1$ than at least $T(K,m_2)$ many points of $g(f(X_i^{r'}))$ are in $Y_i^{\kappa'}\cup Y_i^{R'}$ where the smallest ball containing $T(K,m_2)$ points has radius at least $\frac{T(K,m_2)}{2\kappa'}$ and so Lemma \ref{Lemma:MepBalls} gives $$d_B(f(X),Y)\geq
         d_{EB}(f(g^{-1}(Y_i^{\kappa'}\cup Y_i^{R'}  ),Y_i^{\kappa'}\cup Y_i^{R'})
         \geq\frac{T(K,m_2)}{2}(\frac{1}{\kappa'}-r')\geq \frac{T(K,m)}{2}(\frac{1}{\kappa'}-r') >d_B(X,Y)$$

         \item Case 3: If $g(f(X_i^{r'}))\cap Y_i^{\kappa'}\neq\emptyset$ and $T(K,m_2)\geq 2m_1+1$ than all $2m_1+1$ points of $g(f(X_i^{r'}))$ are in $Y_i^{\kappa'}\cup Y_i^{R'}$ where the smallest ball containing $2m_1+1$ points has radius at least $\frac{m_1}{\kappa'}$ and so Lemma \ref{Lemma:MepBalls} gives 
         $$d_B(f(X),Y)\geq
         d_{EB}(f(X_i^{r'}),g(f(X_i^{r'})))
         \geq \frac{m_1}{\kappa'}-r'm_1\geq m(\frac{1}{\kappa'}-r')>d_B(X,Y)
         $$
         In any case $d_B(X,Y)\leq d_B(f(X),Y)$.
      \end{itemize}

\end{proof}

\subsection{Embedding a finite metric space into $(\PPS^R_r(\R,\kappa),d_{B})$ and $(\PPS^R_r(\R,\kappa),d_{EB})$}

We now seek to use these ``Dials'' to embed a metric space into the space of periodic point sets under the bottleneck distance. Roughly speaking, the strategy we use has three steps. First we use Lemma \ref{Lemma:DialLinear} to fix a collection of dial parameters that will allow us to realize any distance from the metric space. Second we construct a ``Base Motif'' containing many dials initialized with these parameters. Finally, to each element of the metric space we associate an ``Ulterior Motif'' formed by adjusting the dials in the base motif to encode the distance information of that element.

\begin{theorem}
\label{Theorem:DialsB}

    Any finite rational metric space can be isometrically embedded into $(\PPS^R_r(\R,\kappa),d_{B})$ if $2r<\kappa^{-1}<2R$.
    \begin{proof}
        Let $(X,d_X)$ be a finite metric space with $|X|=n$ and points labeled $x_1,\dots,x_n$. We will prove the result by constructing an embedding.

        \begin{itemize}
    \item \textbf{Fixing Required Constants\\}
   
     Note that we take $\kappa'=\kappa$, and then pick $R',r'\in\R^+$ such that
      $$\frac{1}{2R}\leq\frac{1}{R'}<\frac{1}{\kappa'}<\frac{1}{r'}\leq\frac{1}{2r}\text{ and }\frac{d_X(x_i,x_j)}{(R'-r')}\in\N_0 \text{ for all }i,j\in[n]$$
     
     Such a pair of $R',r'$ exists since $X$ is finite. The choice of $\frac{1}{2R}\leq\frac{1}{R'}<\frac{1}{\kappa'}<\frac{1}{r'}\leq\frac{1}{2r}$ ensures that $(r',\kappa',R')\in\K$ and thus valid dial PPS with parameters $K=(r',\kappa',R')$ have covering radius less than $R$ and packing radius greater than $r$ (see Lemma \ref{Lemma:rRforDialPPS}). The requirement that $\frac{d_X(x_i,x_j)}{(R'-r')}\in\N_0$ for all $i,j\in[n]$ ensures that there is always a pair of dial settings to realize any distance in $X$. 

    With $K$ fixed pick $D\in\N$ such that $D>\max_{i,j\in[n]}\left( \frac{d_X(x_i,x_j)}{(R'-r')}\right)$. This gives a maximum to the range of dial settings we will use for distances in $X$. With $K$ and $D$ fixed, pick $m,N\in\N$ via Lemma \ref{Lemma:DialLinear} such that for all $m_i\in[m,m+D]\subset\N$, $\D_K^N(m_i)$ is valid and in the linear regime.

        \item \textbf{Constructing the embedding via ``Base'' and ``Ulterior'' motifs\\}

    Our goal is now to define an embedding of $X$ into $(\PPS^R_r(\R,\kappa),d_{B})$ by associating a dial PPS to each $x_i\in X$. The key idea behind this construction is to consider a ``Base Motif'' determined by $X$, to which small changes are made to transform it into an ``Ulterior Motif'' a given $x_i\in X$. 

    Define $\vec m=(\underset{\text{ times}}{\underbrace{m,\dots,m}})$ then consider the ``Base Motif'' as $\mathcal M_K^N(\vec m)$, a dial motif with $n+2$ dials of size $N$, parameters $K$ the first at setting $0$, the last at setting $D$ and the rest at setting $m$.

    For every $x_i\in X$, we will construct the ``Ulterior Motif'' by adjusting the settings of the dials in the Base Motif. For $x_i\in X$ define $\vec x_i=\left(\frac{d_X(x_i,x_1)}{(R'-r')},\dots,\frac{d_X(x_i,x_n)}{(R'-r')}\right)$. Then define the Ulterior Motif for $x_i$ as $\mathcal M_K^N(\vec m+\vec x_i)$. Naturally each such dial motif gives a dial PPS $X_i=\D PPS_K^N(\vec m+\vec x_i)$.

    The fact that the map from $X$ to $(\PPS^R_r(\R,\kappa),d_{B})$ given by $x_i\mapsto X_i$ is an isometric embedding now follows. Each $X_i$ is in $\PPS^R_r(\R,\kappa)$ by Lemma \ref{Lemma:rRforDialPPS}. Distances are preserved by a combination of the triangle inequality and Lemma $\ref{Corollary:DialwiseBottleneck}$.

\end{itemize}
\end{proof}
\end{theorem}

To adapt this construction for the Euclidean bottleneck distance we attach what we call Guard dials to the base motif; these are additional dials at very large (or small) settings that block large-displacement isometries. The results of Lemma \ref{Lemma:NoPartMatch} then shows that small scale isometries do not reduce bottleneck distance. The combination of these two results allows the embedding to proceed in a manner closely related to the previous result.

\begin{theorem}
\label{Theorem:DialsEB}

    Any finite rational metric space can be isometrically embedded into $(\PPS^R_r(\R,\kappa),d_{EB})$ if $2r<\kappa^{-1}<2R$.
   
    \begin{proof}

            Let $(X,d_X)$ be a finite metric space with $|X|=n$ and points labeled $x_1,\dots,x_n$. We will prove the result by constructing an embedding.

        \begin{itemize}
    \item \textbf{Fixing Required Constants\\}
    All constants are chosen but as in Theorem \ref{Theorem:DialsB}, but with the added requirement that $N$ is chosen such that Lemma \ref{Lemma:NoPartMatch} will block a range of translations.
     
    To make this result self-contained we restate the process of picking constants with the modifications needed. 
   
     Note that we take $\kappa'=\kappa$, and then pick $R',r'\in\R^+$ such that
      $$\frac{1}{2R}\leq\frac{1}{R'}<\frac{1}{\kappa'}<\frac{1}{r'}\leq\frac{1}{2r}\text{ and }\frac{d_X(x_i,x_j)}{(R'-r')}\in\N_0 \text{ for all }i,j\in[n]$$
     
     Such a pair of $R',r'$ exists since $X$ is finite. The choice of $\frac{1}{2R}\leq\frac{1}{R'}<\frac{1}{\kappa'}<\frac{1}{r'}\leq\frac{1}{2r}$ ensures that $(r',\kappa',R')\in\K$ and thus valid dial PPS with parameters $K=(r',\kappa',R')$ have covering radius less than $R$ and packing radius greater than $r$ (see Lemma \ref{Lemma:rRforDialPPS}). The requirement that $\frac{d_X(x_i,x_j)}{(R'-r')}\in\N_0$ for all $i,j\in[n]$ ensures that there is always a pair of dial settings to realize any distance in $X$. 

    With $K$ fixed pick $D\in\N$ such that $D>\max_{i,j\in[n]}\left( \frac{d_X(x_i,x_j)}{(R'-r')}\right)$. This gives a maximum to the range of dial settings we will use for distances in $X$. With $K$ and $D$ fixed pick $M>D$ such that $(M-D)(\frac{1}{\kappa'}-r')>\max_{i,j\in[n]}d_X(x_i,x_j)$, this is the setting we will use for our large guard dial. Next pick $m,N\in\N$ via Lemma \ref{Lemma:NoPartMatch} such that:
    \begin{itemize}
        \item for all $m_i\in[m,m+M]\subset\N$, $\D_K^{N}(m_i)$ is valid and in the linear regime.
        \item $m(\frac{1}{\kappa'}-r')>\max_{i,j\in[n]} d_X(x_i,x_j)$
        \item No translation of magnitude less than $\frac{N}{\kappa'}-r'(m+M)-d_B(X,Y)$ reduces the bottleneck distance between the PPS.
        \item $\frac{N}{\kappa'}-r'(m+M)-D(R'-r')>2(m+M)+D(R'-r')$
    \end{itemize} 
    Note that a large enough $N$ can be chosen since the left hand side of the fourth point grows with $N$ and increasing $N$ will not reduce the linear regime.

    \item \textbf{Constructing the embedding via ``Base'' and ``Ulterior'' motifs\\}

    Our goal is now to define an embedding of $X$ into $(\PPS^R_r(\R,\kappa),d_{B})$ by associating a dial PPS to each $x_i\in X$. The key idea behind this construction is to consider a ``Base Motif'' determined by $X$, to which small changes are made to transform it into an ``Ulterior Motif'' determined by $x_i\in X$. 

   Define $\vec m=(0,\underset{n\text{ times}}{\underbrace{m,\dots,m},m+2D})$ then consider the ``Base Motif'' as $\mathcal M_K^N(\vec m)$, a dial motif with $n+2$ dials of size $N$, parameters $K$ the first at setting $0$, the last at setting $D$ and the rest at setting $m$.

    For every $x_i\in X$, we will construct the ``Ulterior Motif'' by adjusting the settings of the dials in the Base Motif. For $x_i\in X$ define $\vec x_i=\left(0,\frac{d_X(x_i,x_1)}{(R'-r')},\dots,\frac{d_X(x_i,x_n)}{(R'-r')},0\right)$. Then define the Ulterior Motif for $x_i$ as $\mathcal M_K^N(\vec m+\vec x_i)$. Naturally each such dial motif gives a dial PPS $X_i=\D PPS_K^N(\vec m+\vec x_i)$.

    The fact that the map from $X$ to $(\PPS^R_r(\R,\kappa),d_{B})$ given by $x_i\mapsto X_i$ is an isometric embedding now follows. Each $X_i$ is in $\PPS^R_r(\R,\kappa)$ by Lemma \ref{Lemma:rRforDialPPS}. Distances are preserved by a combination of the triangle inequality and Lemma $\ref{Corollary:DialwiseBottleneck}$. 

    \item \textbf{Using ''Guard Dials'' to control Isometries\\}

    It now suffices to show that no isometries will reduce the bottleneck distance between two of  the constructed PPS.

    The inclusion of the dial at setting $0$ and the dial at setting $M$ orients the sets such that no reflection reduce bottlenecking distance so we need only consider translations. This happens since any reflected version of $X$ has the dial at setting $0$ and the dial at setting $m+2D$ in the reverse orientation of $Y$, so at most one of the two guard dials can map into its counterpart.
    
    Since periodic point sets are $\dots$ periodic we need not consider translations with magnitude larger than half a lattice vector.
    
    Note that the bottleneck distance is bound by $D(R'-r')$ since no dials with the same indices can differ in setting by more than $D$. This gives, by Lemma \ref{Lemma:NoPartMatch}, that no translation with magnitude smaller than $\frac{N}{\kappa'}-r'(m+M)-D(R'-r')$ will reduce distance either.
    
    Moreover, each motif has only one dial at setting $M$, any isometry/bijection pair that does not map at least one point from the dense core of this dial back into its counterpart has bottleneck cost at least $(M-D)(\frac{1}{\kappa'}-r')>\max_{i,j\in[n]}d_X(x_i,x_j)$. Thus no translation with magnitude greater than $2(m+M)+D(R'-r')$ will reduce bottleneck distance.

    Therefore, any translation that reduces the bottleneck cost has magnitude at least $\frac{N}{\kappa'}-r'(m+M)-D(R'-r')$ and at most $2(m+M)+D(R'-r')$. By our choice of $N$ these are incompatible bounds and so no translations reduce the bottleneck cost.

    Since no isometries reduce the bottleneck distance, we have an isometric embedding under both $d_B$ and $d_{EB}$.

\end{itemize}

\end{proof}
\end{theorem}

\section{Extension to $\R^d$}\label{sec:dimd}

In this section we seek to extend our embedding results to higher dimensions. The techniques are very similar to the one dimensional setting and all the extensions are conceptually simple. However, there are several key difficulties to a direct extension. The first is finding a suitable construction to play the role of a dial where we can understand and control the bijections. The second major issue is in controlling the difference between the bottleneck and Euclidean bottleneck distance with the new isometries introduced at each new dimension.

These barriers are technical, not conceptual and thus the proofs in this section follow suit, technically involved but conceptually direct. We first generalize many of the tools used $1$-dimensional case.

\begin{lemma}[Projection Bijection]
\label{Lemma:WireCrossnd}
    Let $X=X_1^d$ and $Y=Y_1^d$ be two $d$-dimensional point sets created by taking the (Cartesian) product of $d$ copies of one-dimensional point sets $X_1$ and $Y_1$. Then $$d_B(X_1,Y_1)\leq d_B(X,Y)\leq \sqrt{d}\cdot d_B(X_1,Y_1).$$
\end{lemma}

    \begin{proof}
    Take $D:=d_B(X,Y)$ and consider $S_1$ a finite subset of $X_1$. Define $S\subset X$ to be the set $S:=S_1^d$ of $|S_1|^d$ points in $X$. By Hall's condition for bottleneck distance we have that $|S|\le |Y\cap B_D(S)|$. Moreover, since $S=S_1^d$ we have $B_D(S)\subseteq B_D(S_1)^d$, hence $Y\cap B_D(S)\subseteq (Y_1\cap B_D(S_1))^d$ and therefore $|Y\cap B_D(S)|\le |Y_1\cap B_D(S_1)|^d$. Thus $|S_1|^d=|S|\le |Y\cap B_D(S)|\le |Y_1\cap B_D(S_1)|^d$, which implies $|S_1|\le |Y_1\cap B_D(S_1)|$. Since this holds true for any finite $S_1$ chosen from either $X_1$ or $Y_1$, Hall's condition for bottleneck distance gives the lower bound $d_B(X_1,Y_1)\leq d_B(X,Y)$.

    To establish the upper bound, fix $\varepsilon>0$, then establish a bijection $f'\colon X_1 \to Y_1$ that achieves a bottleneck cost less than $d_B(X_1,Y_1)+\frac{\varepsilon}{\sqrt{d}}$. Index $X_1=\{\dots,x_1,\dots,x_n,\dots\}$ and $Y_1=\{\dots,y_1,\dots,y_n,\dots\}$ such that $f'(x_i) = y_i$. Extend this indexing to
        $X=X_1^d=\{x_{\vec i}\mid \vec i\in[\N]^d\}$ and $Y=Y_1^d=\{y_{\vec i}\mid \vec i\in[\N]^d\}$ in the natural way associated with a cartesian product. Matching points by the map $x_{\vec i}\mapsto y_{\vec i}$ gives $d_B(X,Y)\leq \sqrt d\cdot d_B(X_1,Y_1)+\varepsilon$. Since $\varepsilon$ is arbitrary we have achieved the result.

    \end{proof}

This, and the following quick observation leads to an instant extension of theorem \ref{Theorem:DialsB}.

\begin{lemma}
\label{Lemma:PackingProducts}
    The $d$ fold cartesian product of a one dimensional set with packing/covering radii $r,R$ and density $\kappa$ has packing/covering radii $r,R\sqrt d$ and density $\kappa^d$.
    \begin{proof}
        For density, counts in boxes factor under Cartesian products. For packing radius, the minimal interpoint distance in $X^d$ is the same as in $X$. For covering radius if each coordinate of $z\in\R^d$ is within $R$ of some point of $X$ then $z$ is within Euclidean distance at most $\sqrt d\,R$ of a point of $X^d$.
    \end{proof}
\end{lemma}

\begin{theorem}\label{Theorem:DialsBd}
For $2r<\kappa^{-1}<2R$ and any finite rational metric space $X$ there exists an embedding $f:X\to\PPS^{R \sqrt{d}}_r(\R^d,\kappa^d)$ such that for all $x_i,x_j\in X$ we have $d_X(x_i,x_j)\leq d_{B}(f(x_i),f(x_j))\leq \sqrt{d}\cdot d_X(x_i,x_j)$.
\end{theorem}
\begin{proof}

 Let $f_1:X\to \PPS^{R}_{r}(\R,\kappa)$ be the isometric embedding of $X$ from Theorem \ref{Theorem:DialsB}. Define
$f(x)=f_1(x)^d\subset \R^d,$ where $f_1(x)^d$ is the $d$-fold Cartesian product of $f_1(x)$. By Lemma \ref{Lemma:PackingProducts} the $d$-fold Cartesian product of an element of $\PPS_{r}^{R}(\R,\kappa)$ is an element of $\PPS^{R \sqrt{d}}_r(\R^d,\kappa^d)$ so $f(x)\in\PPS^{R\sqrt d}_r(\R^d,\kappa^d)$, and Lemma \ref{Lemma:WireCrossnd} applied to the point sets $f(x_i)^d$ and $f(x_j)^d$ gives
$$d_X(x_i,x_j)=d_B(f_1(x_i),f_1(x_j))\leq d_B(f(x_i),f(x_j))\leq \sqrt d\, d_B(f_1(x_i),f_1(x_j))=\sqrt d\, d_X(x_i,x_j).$$
\end{proof}

Extending this result to $d_{EB}$, as in Theorem \ref{Theorem:DialsEB} may be as easy. It is possible that one might simply take products of the motifs used in Theorem \ref{Theorem:DialsEB} and the result will hold. However a simple and direct proof of this seems unlikely without developing strong tools to restrict the more complex isometries available in each new dimension.

We will instead use a related, but different construction that in essence leverages the $d$-fold product of one dimensional dials to create a counterpart in higher space. The main tool for controlling the isometries will be dials with extreme settings amended to the edges of the motif as before. We encapsulate key ideas within several lemmas to keep proofs at size that (coarsely) embeds into the human brain.

\begin{lemma}[Hyper-Guard Dials]\label{Lemma:Guardnd}
     Let $X$ and $Y$ be $d$-dimensional point sets created by taking the $d$-fold Cartesian product of dials with all parameters equal and setting $m$ for $X$ and $m'>m$ for $Y$. Then there is a lower bound on $d_B(X,Y)$ that grows linearly as a function of $m'-m$.
     \begin{proof}
         Applying Lemma \ref{Lemma:WireCrossnd} to the result of Lemma \ref{Lemma:Guard} gives
         $$d_B(X,Y)\geq (m'-m)\Bigl(\frac{1}{\kappa'}-r'\Bigr).$$
     \end{proof}
\end{lemma}

\begin{lemma}[Grid-Deviation]
\label{Lemma:GridDeviation}
    Let $\Lambda$ be a $\lambda$ cubical lattice in $\R^d$, that is $\Lambda$ is the lattice generated by a standard orthonormal basis of $\R^d$ scaled by some positive constant $\lambda$.
    Denote the ``Axis'' of $\R^d$ as the sets with all but one coordinate $0$, and call the images of the axis under translation by integer sums of lattice vectors the $\Lambda$-grid-lines of $\R^d$. 

    For any line $L\in\R^d$ not parallel to a $\Lambda$-grid-line and any constant $\delta>0$, the fraction of $L$ within $\delta\lambda$ of a $\Lambda$-grid-line is at most $4\delta$. 
    
    That is, for an interval of $L$ whose length is tending to infinity, the probability a point selected uniformly at random from this interval is within $\delta\lambda$ of a grid line is at most $4\delta$.

    \begin{proof}
         In the case $d=1$ there is nothing to show, so we will assume $d\geq2$. We use a probabilistic density argument, it is likely pure geometry could show the same bound and prove it is tight.

          Let $L$ be a line in $\R^d$ parametrized by $L(t)=\vec l+t\vec \ell$ where $\vec l,\vec\ell\in\R^d$ and $t\in\R$. Let $\{\lambda v_1,\dots,\lambda v_d\}$ be lattice vectors generating $\Lambda$. Note that the $\Lambda$-grid-lines can be partitioned into $d$ sets according to which axis they are parallel to.

          For any $i$ with $\vec\ell_i\neq0$ consider the projection of $\R^d$ onto the $i^{th}$ coordinate. The image of the $d-1$ sets of grid-lines that are constant in $i$ form the set $\lambda\Z$ and the image of $L$ is the whole line $\R$.
          
          For any $\delta$ with $\delta>0$ the fraction of an interval on $\R$ within $\delta\lambda$ of $\lambda\Z$ approaches $\min\{1,2\delta\}$ as the length of the interval approaches infinity. So the projection shows that for each $i$ with $\vec\ell_i\neq0$ the fraction of $L$ within $\delta\lambda$ of any $j$-grid-line with $j\neq i$ is at most $2\delta$.

          There are at least two such choices of $i$, else $L$ is parallel to a grid line. So the union bound over any choice of two such $i$ gives that the fraction of $L$ within $\delta\lambda$ of any grid-line is at most $4\delta$.
        
    \end{proof}

\end{lemma}

The results of this lemma can be restated in the following, nearly equivalent way.

\begin{corollary}\label{Corollary:GridDeviation}
    Let $\Lambda$ be a $\lambda$ cubical lattice in $\R^d$. For any line $L\in\R^d$ not parallel to a $\Lambda$-grid-line and any constants $0<\varepsilon<\delta<\frac{1}{4}$ there is an interval in $L$ with length $2\varepsilon\lambda$ such that every point of this interval is not within $(\delta-\varepsilon)\lambda$ of a $\Lambda$-grid-line.
    \begin{proof}
        Lemma \ref{Lemma:GridDeviation} gives that the fraction of $L$ within $\delta\lambda$ of a $\Lambda$-grid-line is at most $4\delta$. This is less than $1$ since $\delta<\frac{1}{4}$ and thus there is a point $P$ on $L$ not within $\delta\lambda$ of a $\Lambda$-grid-line. The interval of $L$ contained in the $\varepsilon\lambda$ ball of around $P$ is not within $(\delta-\varepsilon)\lambda$ of a $\Lambda$-grid-line.
    \end{proof}
\end{corollary}

\begin{figure}[htbp]
  \centering
  \includegraphics[width=\textwidth]{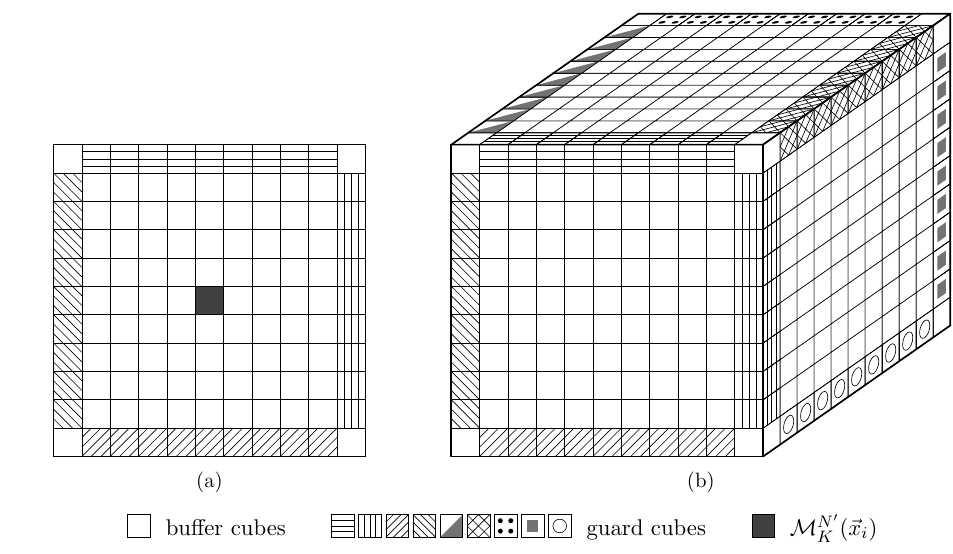}
  \caption{(a)~The two-dimensional and
    (b)~the three-dimensional configuration. The blank cubes
    are the \emph{buffer cubes}, the patterned ones are the \emph{guard cubes}
    (with a different pattern along each edge), and the dark central one is
    $\mathcal{M}_K^{N'}(\vec{x}_i)$. In~(b), the central cube lies in the
    interior and is not visible.}
  \label{fig:cubes}
\end{figure}

\begin{lemma}[Hyper-Guard Rigidity]\label{Lemma:HyperGuardRigidity}

     Let $X_1,\dots,X_n\in\PPS^{R}_r(\R,\kappa)$ be valid dial PPS with identical parameters and setting vectors that are the same length. 
     
     Then there exist periodic point sets $X_1',\dots,X_n'\in\PPS^{R\sqrt d}_r(\R^d,\kappa^d)$ with $d_B(X_i,X_j)\leq d_B(X_i',X_j')\leq\sqrt d ~d_B(X_i,X_j)$ for all $i,j\in[n]$. Moreover every isometry $\phi:\R^d\to\R^d$ whose linear part is not the identity increases the bottleneck distance between any pair of $X_i',X_j'$. In other words, the only isometries that do not increase the bottleneck distance are pure translations.

    \begin{proof}
    Let $X_1,\dots,X_n$ be as above, take $\vec x_i$ to be the setting vector of the dial motifs used to construct $X_i$.

    \begin{itemize}
        \item \textbf{Step I: Fixing a separation threshold and extreme settings\\}

        Pick some $D$ larger than $\sqrt d~\max_{i,j\in[n]} d_B(X_i,X_j)$.

        Let $\kappa$ be the (one-dimensional) density parameter of the dials used in the dial product construction. Pick $d2^{d-1}$ distinct choices of ``extreme settings'' of hyper-guard dials, one for each edge of a $d$-dimensional hypercube, so that any two distinct such settings (and also any such setting versus setting $0$) differ by more than $2D\kappa$. By this choice, Lemma \ref{Lemma:Guardnd} implies that any two corresponding hyper-guard dials at distinct extreme settings (or at setting $0$) have bottleneck distance greater than $2D$. Pick $N'>N$ large enough so that dials at any of the extreme settings are valid.

        \item \textbf{Step II: Constructing the ``Base'' and ``Ulterior'' Motifs\\}

        We construct the motif of each $X_i'$ by assembling many $d$ dimensional cubes. Each such cube is the $d$-fold product of a dial motif with parameters $K$ and $N'$ thus the final result will have the required packing/covering radii and density.

         The ``Buffer cubes'' will be produced as the $d$-fold product of a dial motif with all settings at $0$, that is, $\mathcal M_K^{N'}(0\cdot\vec x_i)$.
         
         The ``Guard cubes'' will be produced by the $d$-fold product of the dial motif whose settings are the distinct extreme settings fixed in step one.

         The base motif will be constructed by arranging $11^d$ buffer cubes into a large hypercube, then replacing the $9$ buffer cubes along each edge with guard cubes, giving each edge a distinct extreme setting (corner cubes may be kept at setting 0). That is, given an edge $\ell$, choose for it a distinct extreme setting $m_\ell$, and replace the 9 buffer cubes along it with $\mathcal M_K^{N'}(m_\ell, \ldots, m_\ell)$.

         Finally, the ulterior motif (see Figure \ref{fig:cubes}) for any $X_i'$ is produced by replacing the buffer cube in the center by a ``configuration cube'', the $d$-fold product of the dial motif $\mathcal M_K^{N'}(\vec x_i)$.

         These motifs naturally give rise to periodic point sets when combined with the appropriate cubical lattice.

        Since the guard and buffer dials added by the base motif are identical for all $X_i',X_j'$, matching the buffer and guard dials identically has zero cost under the bottleneck metric. So matching the interior region realizing $X_i$ to that realizing $X_j$ using the natural bijection, we have $d_B(X_i',X_j')\leq \sqrt d~ d_B(X_i,X_j)$. 
        
        On the other hand, any bijection $f:X_i'\to X_j'$ of bottleneck cost $<D$ must match each guard cube to the corresponding guard cube with the same extreme setting, since two distinct extreme settings give bottleneck distance $>2D$ by Lemma~\ref{Lemma:Guardnd}$.$ Hence $f$ also matches the central configuration cube of $X_i'$ to that of $X_j'$, so restricting $f$ to those cubes and applying Lemma~\ref{Lemma:WireCrossnd} gives $d_B(X_i',X_j')\ge d_B(X_i,X_j)$.
        \item \textbf{Step III: Ruling out non-translations\\}

        Let $\phi:\R^d\to\R^d$ be an isometry whose linear part is not the identity. Let $\lambda$ be such that the lattice of each $X'_i$ is the $\lambda$-cubical lattice denoted $\Lambda.$

        If the linear part of $\phi$ does not send $\Lambda'$-grid-lines to $\Lambda'$-grid-lines, then the image of some edge of a $\Lambda'$-unit cell is a line $L$ not parallel to any $\Lambda'$-grid-line. Applying Corollary \ref{Corollary:GridDeviation} with $\lambda=\lambda$, $\varepsilon=\frac{1}{11}$ and $\delta=\frac{1}{5}$ yields that $\phi$ must send the dense core of a guard cube at least two full buffer cube lengths into the interior buffer region. The extreme settings were chosen such that this would increase the bottleneck distance via lemma \ref{Lemma:MepBalls}.

        Otherwise, the linear part of $\phi$ permutes the coordinate axes and possibly reverses their orientations. Since the guard dials on each edge of the unit cell were assigned distinct extreme settings chosen in step 1, any nontrivial permutation or reversal must match two guard dials at distinct extreme settings and thus will fail to reduce the bottleneck distance. This because the settings of the guard dials were chosen such that any attempt to match distinct settings will force a large bottleneck distance via Lemma \ref{Lemma:Guardnd}. Thus, $d_B(\phi(X_i'),X_j')>D\geq d_B(X_i',X_j')$, for any isometry whose linear part is not the identity as required.     
    \end{itemize}
    \end{proof}
\end{lemma}

These lemmas now give an extension of our (non)-embedding results.

\begin{theorem}\label{Theorem:DialsEBd}

For $2r<\kappa^{-1}<2R$, and any rational finite metric space $X$ there exists a function $f:X\to \PPS^{R\sqrt d}_r(\R^d,\kappa^d)$ such that for all $x_i,x_j\in X$ we have $d_X(x_i,x_j)\leq d_{EB}(f(x_i),f(x_j))\leq\sqrt{d}\cdot d_X(x_i,x_j)$.

    \end{theorem}
    \begin{proof}

    Let $(X,d_X)$ be a rational finite metric space with $|X|=n$ and points labeled $x_1,\dots,x_n$.
       
        Apply the one-dimensional construction (Theorem \ref{Theorem:DialsEB}) in $\R$ and then take $d$-fold Cartesian products as in Theorem \ref{Theorem:DialsBd} to obtain periodic point sets $X_1,\dots,X_n\in\PPS^R_r(\R^d,\kappa)$ whose bottleneck distances satisfy
        $d_X(x_i,x_j)\leq d_B(X_i,X_j)\leq \sqrt d\cdot d_X(x_i,x_j)$ by Lemma \ref{Lemma:WireCrossnd}.

        Apply Lemma \ref{Lemma:HyperGuardRigidity} to $X_1,\dots,X_n$ to obtain guarded configurations $X_1',\dots,X_n'\in\PPS^{R\sqrt d}_r(\R^d,\kappa^d)$ such that the only potential isometries are pure translations.

        Since the only potential isometries are translations, projecting to any coordinate and repeating the argument used to rule out translations in Theorem~\ref{Theorem:DialsEB} shows that no translation can reduce the bottleneck distance. Therefore $d_{EB}(X_i',X_j')=d_B(X_i',X_j')$, and the bounds from the first paragraph give
        $$d_X(x_i,x_j)\leq d_{EB}(X_i',X_j')\leq \sqrt d\cdot d_X(x_i,x_j).$$
    \end{proof}

\section{Coarse non-embeddability of $\PPS^R_r(\R^d,\kappa)$}
\label{sec:nonembedding}

In this section we combine the embeddings of Sections~\ref{sec:dials} and~\ref{sec:dimd} with an obstruction of Lafforgue, in the form given by Garber, Virk and Zava \cite[Theorem~5.1]{Garber2023-yv}. The outcome is that the spaces of periodic point sets considered here do not coarsely embed into any uniformly convex Banach space, and in particular not into Hilbert space.

\begin{definition}[Coarse embedding]
\label{Definition:CoarseEmbedding}
Let $\rho_-,\rho_+:[0,\infty)\to[0,\infty)$ be non-decreasing functions with $\lim_{t\to\infty}\rho_-(t)=\infty$. A map $f:(X,d_X)\to(Y,d_Y)$ between metric spaces is a \textbf{$(\rho_-,\rho_+)$-coarse embedding} if
$$\rho_-\bigl(d_X(x,x')\bigr)\leq d_Y\bigl(f(x),f(x')\bigr)\leq\rho_+\bigl(d_X(x,x')\bigr)\qquad\text{for all }x,x'\in X.$$
A map is a \textbf{coarse embedding} if it is a $(\rho_-,\rho_+)$-coarse embedding for some such pair. A family of maps $\{i_k:X_k\to Y\}_{k\in\N}$ is a \textbf{coarse embedding} if there is a single pair $(\rho_-,\rho_+)$ such that every $i_k$ is a $(\rho_-,\rho_+)$-coarse embedding.
\end{definition}

\begin{definition}[Coarse disjoint union, {\cite[Section~5.1]{Garber2023-yv}}]
\label{Definition:CoarseDisjointUnion}
Let $\{X_k\}_{k\in\N}$ be a sequence of metric spaces. A metric space $Z$ \textbf{contains a coarse disjoint union} of $\{X_k\}_{k\in\N}$ if there is a coarse embedding $\{i_k:X_k\to Z\}_{k\in\N}$ such that
$$\operatorname{dist}\bigl(i_n(X_n),i_m(X_m)\bigr)\to\infty\qquad\text{as } n+m\to\infty,\ n\neq m.$$
\end{definition}

\begin{theorem}[Lafforgue \cite{Lafforgue2008}; see {\cite[Theorem~5.1]{Garber2023-yv}}]
\label{Theorem:Lafforgue}
There exists a sequence $\{X_k\}_{k\in\N}$ of finite metric spaces such that any metric space containing a coarse disjoint union of $\{X_k\}_{k\in\N}$ does not coarsely embed into any uniformly convex Banach space.
\end{theorem}

The spaces $X_k$ in \cite{Lafforgue2008} are expander graphs. We do not need their structure, since the following observation reduces any sequence of finite metric spaces to one with integer distances.

\begin{remark}[Rounding]
\label{Remark:Rounding}
For a metric space $(X,d)$ put $d'(x,y)=\lceil d(x,y)\rceil$. Then $d'$ is a metric: it vanishes exactly on the diagonal, and $\lceil a+b\rceil\leq\lceil a\rceil+\lceil b\rceil$ gives the triangle inequality. Moreover $d\leq d'<d+1$. Consequently, if $\{i_k:(X_k,d_k')\to Z\}_{k\in\N}$ is a family of $(\rho_-,\rho_+)$-coarse embeddings, then the same maps form a family of $(\rho_-,\rho_+(\,\cdot+1))$-coarse embeddings of $(X_k,d_k)$, and the separation condition of Definition~\ref{Definition:CoarseDisjointUnion} does not involve the metrics on the $X_k$. Hence if $Z$ contains a coarse disjoint union of $\{(X_k,d_k')\}_{k\in\N}$, it contains one of $\{(X_k,d_k)\}_{k\in\N}$.
\end{remark}

We record what the proofs of Theorems~\ref{Theorem:DialsEB} and~\ref{Theorem:DialsEBd} provide beyond their statements.

\begin{remark}[Free parameters in the constructions]
\label{Remark:FreeParameters}
Fix $r,R,\kappa$ with $2r<\kappa^{-1}<2R$ and let $X$ be a finite metric space with integer distances.
\begin{enumerate}
    \item In the proof of Theorem~\ref{Theorem:DialsEB} the triple $K=(r',\kappa,R')$ may be any element of $\K$ with $2r\leq r'<\frac1\kappa<R'\leq 2R$ and $\frac{1}{R'-r'}\in\N$; then every distance of $X$ is an integer multiple of $R'-r'$. The setting of the large guard dial is only required to exceed a bound depending on $X$ and $K$, so it can be taken as large as we like. Each image is a dial periodic point set of density $\kappa$ whose lattice is $P\Z$ for some $P>0$, and whose motif contains this guard dial. A dial at setting $G$ contains the $2G+1$ points $\{r'i\mid i\in\Z,\ |i|\leq G\}$, up to translation.
    \item In the proof of Theorem~\ref{Theorem:DialsEBd} the extreme settings of Lemma~\ref{Lemma:HyperGuardRigidity} are only required to exceed bounds depending on the one-dimensional configurations, so they can be taken as large as we like. Each image is a periodic point set of density $\kappa^d$ whose lattice is $P\Z^d$ for some $P>0$, and whose motif contains a guard cube. A guard cube with extreme setting $G$ contains $\{r'(i_1,\dots,i_d)\mid i_j\in\Z,\ |i_j|\leq G\}$, up to translation.
\end{enumerate}
A triple as in (1) exists: for $q\in\N$ put $r'=\frac1\kappa-\frac1{2q}$ and $R'=\frac1\kappa+\frac1{2q}$; then $R'-r'=\frac1q$, and $2r\leq r'$, $R'\leq 2R$ hold for all large $q$.
\end{remark}

The next lemma makes the guard dials of different spaces far apart. It applies in every dimension.

\begin{lemma}[Separation]
\label{Lemma:Separation}
Let $d\geq1$, $\kappa>0$, $0<r'<\frac1\kappa$, $G\in\N$ and $P>0$. Let $X,Y\subset\R^d$ be periodic point sets of density $\kappa^d$, where $Y$ is invariant under translations by $P\Z^d$ and $X$ contains a translate of
$$B_G=\{r'(i_1,\dots,i_d)\mid i_j\in\Z,\ |i_j|\leq G\}.$$
Then
$$d_B(X,Y)\geq d_{EB}(X,Y)\geq G\Bigl(\frac1\kappa-r'\Bigr)-\sqrt d\,P.$$
\end{lemma}

\begin{proof}
Let $\phi$ be an isometry of $\R^d$ and $f:\phi(X)\to Y$ a bijection whose bottleneck cost $c$ is finite. Let $Q\subset\phi(X)$ be the image under $\phi$ of the translate of $B_G$; it has $(2G+1)^d$ points and lies in a closed cube $C$ of side $2Gr'$, possibly rotated. Every point of $f(Q)$ lies in the Euclidean $c$-neighbourhood $N_c(C)$.

We count the points of $Y$ in $N_c(C)$. The cells $z+[0,P)^d$, $z\in P\Z^d$, are disjoint and have volume $P^d$. Since $Y$ is invariant under $P\Z^d$, all cells contain the same number of points of $Y$, and since $Y$ has density $\kappa^d$, this number is $\kappa^dP^d$. A cell meeting $N_c(C)$ has diameter $\sqrt d\,P$, so it lies in $N_{c+\sqrt d P}(C)$, which is contained in a cube of side $2Gr'+2c+2\sqrt d\,P$ parallel to $C$. Hence at most $(2Gr'+2c+2\sqrt dP)^d/P^d$ cells meet $N_c(C)$, and
$$|Y\cap N_c(C)|\leq\kappa^d\bigl(2Gr'+2c+2\sqrt d\,P\bigr)^d.$$
Since $f$ is injective, $(2G+1)^d\leq\kappa^d(2Gr'+2c+2\sqrt d\,P)^d$, that is,
$$c\geq\frac{2G+1}{2\kappa}-Gr'-\sqrt d\,P>G\Bigl(\frac1\kappa-r'\Bigr)-\sqrt d\,P.$$
Taking the infimum over $\phi$ and $f$ gives the bound for $d_{EB}$, and $d_B\geq d_{EB}$.
\end{proof}

\begin{proposition}[Coarse disjoint unions in dimension one]
\label{Proposition:CDU1}
Let $2r<\kappa^{-1}<2R$ and let $\{X_k\}_{k\in\N}$ be a sequence of finite metric spaces with integer distances. There are maps $i_k:X_k\to\PPS^R_r(\R,\kappa)$ such that, for $d_\ast\in\{d_B,d_{EB}\}$,
\begin{enumerate}
    \item $d_\ast\bigl(i_k(x),i_k(y)\bigr)=d_{X_k}(x,y)$ for all $k$ and all $x,y\in X_k$, and
    \item $d_\ast\bigl(i_k(x),i_{k'}(y)\bigr)\geq k+k'$ for all $k\neq k'$, $x\in X_k$ and $y\in X_{k'}$.
\end{enumerate}
In particular, $(\PPS^R_r(\R,\kappa),d_B)$ and $(\PPS^R_r(\R,\kappa),d_{EB})$ contain a coarse disjoint union of $\{X_k\}_{k\in\N}$.
\end{proposition}
\begin{proof}
Fix $K=(r',\kappa,R')$ as in Remark~\ref{Remark:FreeParameters}(1). We construct $i_k$ by induction on $k$. Suppose $i_1,\dots,i_{k-1}$ are constructed. Each of the finitely many periodic point sets $i_{k'}(y)$, $k'<k$, $y\in X_{k'}$, is invariant under translations by $P\Z$ for some $P>0$; let $P_{<k}$ be the largest of these $P$ (put $P_{<1}=0$). Apply the construction of Theorem~\ref{Theorem:DialsEB} to $X_k$ with this $K$ and with the large guard dial at a setting $G_k$ satisfying
$$G_k\Bigl(\frac1\kappa-r'\Bigr)\geq 2k+P_{<k},$$
which is possible by Remark~\ref{Remark:FreeParameters}(1). This gives $i_k$ with property~(1) for $d_{EB}$ and $d_B$, by Theorem~\ref{Theorem:DialsEB}.

For (2), since $d_\ast$ is symmetric it suffices to treat $k'<k$; let $x\in X_k$ and $y\in X_{k'}$. The set $i_k(x)$ contains a translate of $B_{G_k}$, and $i_{k'}(y)$ has density $\kappa$ and is invariant under translations by $P\Z$ for some $P\leq P_{<k}$. Lemma~\ref{Lemma:Separation} with $d=1$ gives
$$d_B\bigl(i_k(x),i_{k'}(y)\bigr)\geq d_{EB}\bigl(i_k(x),i_{k'}(y)\bigr)\geq G_k\Bigl(\frac1\kappa-r'\Bigr)-P_{<k}\geq 2k>k+k'.$$
By (1) the family $\{i_k\}$ is a coarse embedding with $\rho_-(t)=\rho_+(t)=t$, and by (2) the distance between $i_k(X_k)$ and $i_{k'}(X_{k'})$ tends to infinity as $k+k'\to\infty$.
\end{proof}

\begin{proposition}[Coarse disjoint unions in dimension $d$]
\label{Proposition:CDUd}
Let $d\geq1$, $2r<\kappa^{-1}<2R$, and let $\{X_k\}_{k\in\N}$ be a sequence of finite metric spaces with integer distances. There are maps $i_k:X_k\to\PPS^{R\sqrt d}_r(\R^d,\kappa^d)$ such that, for $d_\ast\in\{d_B,d_{EB}\}$,
\begin{enumerate}
    \item $d_{X_k}(x,y)\leq d_\ast\bigl(i_k(x),i_k(y)\bigr)\leq\sqrt d\,d_{X_k}(x,y)$ for all $k$ and all $x,y\in X_k$, and
    \item $d_\ast\bigl(i_k(x),i_{k'}(y)\bigr)\geq k+k'$ for all $k\neq k'$, $x\in X_k$ and $y\in X_{k'}$.
\end{enumerate}
In particular, $(\PPS^{R\sqrt d}_r(\R^d,\kappa^d),d_B)$ and $(\PPS^{R\sqrt d}_r(\R^d,\kappa^d),d_{EB})$ contain a coarse disjoint union of $\{X_k\}_{k\in\N}$.
\end{proposition}
\begin{proof}
The proof is that of Proposition~\ref{Proposition:CDU1}, with Theorem~\ref{Theorem:DialsEBd} in place of Theorem~\ref{Theorem:DialsEB} and Remark~\ref{Remark:FreeParameters}(2) in place of Remark~\ref{Remark:FreeParameters}(1). At step $k$ choose all extreme settings at least $G_k$, where
$$G_k\Bigl(\frac1\kappa-r'\Bigr)\geq 2k+\sqrt d\,P_{<k}.$$
Then each $i_k(x)$ contains a guard cube with extreme setting $G\geq G_k$, hence a translate of $B_G\supseteq B_{G_k}$. As before, Lemma~\ref{Lemma:Separation} with $Y=i_{k'}(y)$, $k'<k$, gives $d_\ast(i_k(x),i_{k'}(y))\geq G_k(\frac1\kappa-r')-\sqrt d\,P_{<k}\geq 2k>k+k'$, which is (2). Property (1) is Theorem~\ref{Theorem:DialsEBd}, so $\{i_k\}$ is a coarse embedding with $\rho_-(t)=t$ and $\rho_+(t)=\sqrt d\,t$.
\end{proof}

\begin{theorem}\label{thm:main}
Let $2r<\kappa^{-1}<2R$. Then $(\PPS^R_r(\R,\kappa),d_B)$ and $(\PPS^R_r(\R,\kappa),d_{EB})$ do not coarsely embed into any uniformly convex Banach space. In particular, they do not coarsely embed into a Hilbert space.
\end{theorem}
\begin{proof}
Let $\{X_k\}_{k\in\N}$ be the sequence of Theorem~\ref{Theorem:Lafforgue}, and let $X_k'$ denote $X_k$ with its distances rounded up as in Remark~\ref{Remark:Rounding}. By Proposition~\ref{Proposition:CDU1} both spaces contain a coarse disjoint union of $\{X_k'\}_{k\in\N}$, hence of $\{X_k\}_{k\in\N}$ by Remark~\ref{Remark:Rounding}. Theorem~\ref{Theorem:Lafforgue} completes the proof.
\end{proof}

\begin{theorem}\label{thm:main2}
Let $d\geq1$ and $2r<\kappa^{-1}<2R$. Then $(\PPS^{R\sqrt d}_r(\R^d,\kappa^d),d_B)$ and $(\PPS^{R\sqrt d}_r(\R^d,\kappa^d),d_{EB})$ do not coarsely embed into any uniformly convex Banach space. In particular, they do not coarsely embed into a Hilbert space.
\end{theorem}
\begin{proof}
As for Theorem~\ref{thm:main}, with Proposition~\ref{Proposition:CDUd} in place of Proposition~\ref{Proposition:CDU1}.
\end{proof}

\begin{remark}
\label{Remark:NonEmbeddingContext}
\begin{enumerate}
    \item Hilbert spaces are uniformly convex. For the Hilbert space case one may also use the spaces $(\Z_n)^m$ and the result of Dranishnikov, Gong, Lafforgue and Yu \cite[Proposition~6.3]{Dranishnikov2002-cr} in place of Theorem~\ref{Theorem:Lafforgue}; the argument above applies verbatim, since these spaces have integer distances.
    \item For $d\geq2$ the theorems cover the range $2r<\kappa^{-1}<2R$ coming from cubic products. The question for $(r,R)$ between this range and the optimal packing and covering radii remains open; compare \cite[Remark~2.15]{Garber2023-yv}.
\end{enumerate}
\end{remark}

\section{Lattice Results}

 As shown in the previous sections, restrictions on the packing/covering radius are not a significant enough structural obstruction to prevent the construct of embedding obstructions. A far stronger restriction is to require that the motif be a single point, this is the setting of a Lattice space.

This section presents a few results that show that a large class of lattice spaces embed into Hilbert space. Our general technique is to show that these spaces are coarsely ultra metric. Towards this end, our first goal is to establish an upper bound on the bottleneck distance between lattices.

\begin{definition} [Lattice cells]
    Let $X$ be a lattice with basis vectors $\Lambda_X=\{x_1,\dots,x_d\}$. To a lattice point $x=a_1x_1+\dots+a_dx_d\in X$ we associate the region $\{x'=x+b_1x_1+\dots b_dx_d\in \R^d|0\leq b_i<1\}$ and call this the lattice cell of $x$. Note that all lattice cells are translations by lattice vectors of each other. Notice that the cells of two lattices having identical volume is equivalent to the two lattices having identical density.
\end{definition}

We note that, the description of a lattices cells is dependent on the choice of basis, and that two identical lattices may have different sets of cells if this choice is not made consistently. Fortunately, the following result holds true regardless of the choice of basis.

\begin{lemma}\label{Lemma:LatticeUpperBound}
     The bottlenecking distance between lattices with identical density is at most the sum the diameters of their cells.
     \begin{proof}

     Construct a bipartite graph $G$ whose vertices are the cells of the two lattices, with edges between two vertices if the associated cells overlap. No finite collection of cells from one lattice can be covered by finitely many cells from the other lattice since the cells of the two lattice have identical volume. Thus, any finite subset of either partition class of $G$ has at least as many neighbors as members. So $G$ admits a perfect matching by Hall's Theorem \cite{Hall1948, Hall1986}.
     Now, composing the natural bijections between the lattice points and cells of $X$ with the bijection between the cells of $X$ and the cells of $Y$ and then the natural bijections between the lattice cells and points of $Y$, a bijection between the points of $X$ and $Y$ is produced. Since this bijection matches only points on the boundary of lattice cells that overlap, no point is farther than the sum of the diameters of the cells from its image, as required.
     \end{proof}
\end{lemma}

This upper bound is quite strong and will hold for any pair of lattices. A general lower bound has proven more elusive. To proceed forward we restrict our focus to a rigid class of lattices, with a natural choice of basis.

\begin{definition}[Orthogonal Lattice]
    A lattice $X\in\mathrm{Latt}(\R^d,\kappa)$ is said to be an orthogonal lattice if each of its basis vectors is a scaler multiple of one of the standard basis vectors of $\R^d$.
\end{definition}

We formalize the results of Lemma \ref{Lemma:LatticeUpperBound} when restricted to the class of orthogonal lattices in the following.

\begin{corollary}
\label{Corollary:OrthoUpperBound}
     Let $X,Y$ be orthogonal lattices with identical density, let $\Lambda_X=\{\vec x_1,\dots,\vec x_d\}$ and $\Lambda_Y=\{\vec y_1,\dots,\vec y_d \}$ be respective sets of basis vectors. Then $$d_{EB}(X,Y)\leq d_B(X,Y)\leq 2d\max\{\|\lambda\|\mid \lambda\in(\Lambda_X\cup\Lambda_Y)\setminus\Lambda_X\cap\Lambda_Y\}$$
\end{corollary}
\begin{proof}
    Since the Euclidean bottlenecking distance is bounded above by the bottlenecking distance we will only prove the upper bound for that case. Observe that vectors shared between the two lattices are not relevant since adding a common vector to two lattices will not increase the bottleneck distance between them. We consider the sub-lattice of $X$ and $Y$ that are produced by the set of vectors not shared. Now, since the diameter of a lattice cell is at most the sum of the magnitudes of the at most $d$ lattice vectors an application of Lemma \ref{Lemma:LatticeUpperBound} produces the result.
\end{proof}

This establishes the upper bound our embedding result will rely on. The lower bound follows from two quick observations, encapsulated by the two following lemmas.

\begin{lemma}[No Gap Hopping]\label{Lemma:NoGapHop}
    Let $x$ and $y$ be real numbers such that $x>y>0$. Then, for any $b\in\R$ there is some $k\in\Z$ such that for all $l\in\Z$ $|(b+yk)-xl|\geq \frac{1}{4}\max\{x,y\}$. 
    \begin{proof}

        If $y\in(0,\frac{x}{4})$ then a $k'$ can be chosen then a $k'$ can be chosen such that $b+k'y\in[\frac{x}{4},\frac{3x}{4}]$ and so we are done by picking $k=k'$.

        If $y\in(\frac{3x}{4},x)$ then $k'$ can be chosen large enough that $b+k'y'\in[k'x+\frac{x}{4},k'x+\frac{3x}{4}]$ and so we are done by picking $k=k'$.

        If $y\in[\frac{x}{4},\frac{3x}{4}]$ then there is a $k'$ and $l'$ such that $b+k'y\in(\frac{xl'}{4},\frac{3xl'}{4})$ and we are done by picking $k=k'$.
        
    \end{proof}
\end{lemma}

\begin{definition}[Lattice Layers]
Let $X\subset\R^d$ be a lattice, we define a layer $L\subset\R^d$ of the lattice $X$ to be a sublattice of $X$ where there is a vector $w$ such that $X=\{l+nw|l\in L, n \in\Z$. Call the magnitude of the component of the shortest such vector $w$ perpendicular to all lattice vectors of $L$ the layer spacing of $L$.
    
\end{definition}

\begin{lemma}[Layer Alignment]

Let $X,Y\in\Latt(\R^d,\kappa)$ be lattices, Let $f\in\Isom(\R^d)$ be an isometry. If $L_X$ is layer of $X$ with layer spacing at greater than $4d_B(X,f(Y))$. Then $Y$ must have a layer $L_Y$ with the same layer spacing such that $f(L_Y)$ is contained within the $d_B(X,f(Y))$ neighborhood of $L_X$.
    
\end{lemma}
\begin{proof} The collection of lattice points within $d_B(X,f(Y))$ of the layer $L_X$ must form a layer of the lattice $Y$ else there would be a lattice point of $Y$ whose  image under $f$ is not within $d_B(X,f(Y))$ of a lattice point of $X$. This layer must have spacing equal to the spacing of $L_X$, else Lemma $\ref{Lemma:NoGapHop}$ would imply the existence of a lattice point of $Y$ whose  image under $f$ is not within $d_B(X,f(Y))$ of a lattice point of $X$.
\end{proof}

This gives rise to a natural lower bound on the (Euclidean) bottlenecking distance.

\begin{corollary}
\label{Corollary:OrthoLowerBound}
    Let $X,Y$ be orthogonal lattices with identical density, and let $\Lambda_X=\{\vec x_1,\dots,\vec x_d\}$ and $\Lambda_Y=\{\vec y_1,\dots,\vec y_d\}$ be the standard orthogonal bases of $X$ and $Y$.
    
    Then
    $$
    \frac{1}{4}\max\{\|\lambda\|\mid \lambda\in(\Lambda_X\cup\Lambda_Y)\setminus(\Lambda_X\cap\Lambda_Y)\}\leq d_B(X,Y).
    $$

    Moreover, if $\|\Lambda_X\|$ and $\|\Lambda_Y\|$ denote the multisets of the magnitudes of the lattice vectors, then
    $$
    \frac{1}{4}\max\{\|\lambda\|\mid \lambda\in(\|\Lambda_X\|\cup\|\Lambda_Y\|)\setminus(\|\Lambda_X\|\cap\|\Lambda_Y\|)\}\leq d_{EB}(X,Y).
    $$

    Here the set difference respects multiplicity.
\end{corollary}
\begin{proof}
    For the $d_B$ result, assume that the lattice vector that achieves the maximum is a vector of the lattice $X$, call this vector $\lambda$, denote projection onto the $\lambda$ axis with the function $\pi_\lambda$. Note that the projection of $X$ onto the $\lambda$ axis is the set $\|\lambda\|\Z$ (i.e. $\pi_\lambda(X)=\|\lambda\|\Z$). Consider that if $\lambda'$ is the lattice vector of $Y$ parallel to $\lambda$ then $\pi_\lambda(Y)=\|\lambda'\|\Z$ and so applying Lemma $\ref{Lemma:NoGapHop}$ gives the result.

    For the $d_{EB}$ result, let $f\in\Isom(\R^d)$ be any isometry, and let $M=\max\{\|\lambda\|\mid \lambda\in(\|\Lambda_X\|\cup\|\Lambda_Y\|)\setminus\|\Lambda_X\|\cap\|\Lambda_Y\|\}$. Assume WOLG that $X$ has more basis vectors of magnitude $M$ than $Y$. 

    The image of any basis vector of $Y$ with magnitude greater than or equal to $M$ must be parallel to a basis vector of $X$ with the same magnitude, else there would be a layer of $X$ with layer spacing more than $4d_B(X,f(Y))$ and no layer of $Y$ with the same layer spacing contained within the $d_B(X,f(Y))$ neighborhood of $L_X$.  

    With all lattice vectors of $Y$ with magnitude $M$ or larger accounted for, pick $\lambda,\lambda'$ such that $\lambda$ is a basis vector of $X$ with $\|\lambda\|=M$ and $\lambda'$ is a basis vector of $Y$ with $\|\lambda'\|<M$ and $f(\lambda')$ not orthogonal to $\lambda$. Such a pair of basis vectors exists since the span of basis vectors of $X$ with magnitude $M$ is of higher dimension than the span of basis vectors of $Y$ with magnitude $M$.

    The image of the lattice points of $Y$ on the $\lambda'$ axis projected onto the $\lambda$ axis $\pi_\lambda(f(\lambda'\Z))$ is the set $\pi_\lambda(f(0))+(f(\lambda')\cdot \lambda)\Z$ where $\pi_\lambda(f(0))$ denotes the image of the origin and $(f(\lambda')\cdot \lambda)$ denotes the vector dot product between the image of $\lambda'$ under the isometry and $\lambda$, while the image of $X$ under this projection is the set $\|\lambda\|\Z$. Therefore applying Lemma~\ref{Lemma:NoGapHop} gives the result.
\end{proof}

\begin{proposition}
\label{PropOrthLatt}
    For any fixed density and dimension, the set of orthogonal lattices under either $d_B$ or $d_{EB}$ is quasi-ultra-metric and thus has asymptotic dimension 0 and embeds into Hilbert space.
\end{proposition}

    \begin{proof}
    We will show that the spaces are quasi-ultra-metric by producing an embedding into the space whose elements are $d$-tuples of positive real numbers under the ``maximum difference'' metric $$d_\Delta(\vec x,\vec y):=\begin{cases}
     0 &\text{ if } \vec x=\vec y\\
        \max_{i\in[d]}\{x_i,y_i|x_i\neq y_i\} &\text{ else}
    \end{cases}$$.

    For the bottlenecking distance this embedding will be produced by sending an orthogonal lattice with standard basis $\Lambda_X=\{\vec x_1,\dots,\vec x_d\}$ to the tuple $(\|x_1\|,\dots,\|x_d\|)$. For the Euclidean bottlenecking distance the embedding will be the same, but done under the assumption that we first pick an isometric representative of the class of $X$ where $x_1\leq x_2\leq\dots\leq x_d$.

    Under $d_B$ applying the bounds Corollaries $\ref{Corollary:OrthoUpperBound}$ and \ref{Corollary:OrthoLowerBound} yields
        $$\frac{1}{4}\max\{\|\lambda\|\mid \lambda\in(\Lambda_X\cup\Lambda_Y)\setminus\Lambda_X\cap\Lambda_Y\}\leq d_B(X,Y)\leq2d\max\{\|\lambda\|\mid \lambda\in(\Lambda_X\cup\Lambda_Y)\setminus\Lambda_X\cap\Lambda_Y\}$$

        Under $d_{EB}$ applying the bounds Corollaries $\ref{Corollary:OrthoUpperBound}$ and \ref{Corollary:OrthoLowerBound} yields
        $$\frac{1}{4}\max\{\|\lambda\|\mid \lambda\in(\|\Lambda_X\|\cup\|\Lambda_Y\|)\setminus(\|\Lambda_X\|\cap\|\Lambda_Y\|)\}\leq d_{EB}(X,Y)<2d\max\{\|\lambda\|\mid \lambda\in(\|\Lambda_X\|\cup\|\Lambda_Y\|)\setminus(\|\Lambda_X\|\cap\|\Lambda_Y\|)\}.$$

    \end{proof}

\section{Acknowledgments} Žiga Virk was supported by the Slovenian Research and Innovation Agency grant No. P1-0292. Atish Mitra was partially supported by NIH INBRE (IDeA Network of Biomedical Research Excellence) under MSU contract number G225-26-WB887. 

 \bibliography{main}
\bibliographystyle{plain}
\end{document}